\documentclass[11pt]{amsart}
\usepackage[T1]{fontenc}
\usepackage[utf8]{inputenc}
\usepackage[margin=1in]{geometry}
\usepackage{lmodern,microtype}
\usepackage{amsmath,amssymb,amsthm,mathtools}
\usepackage{booktabs,enumitem}
\usepackage{pgfplots}

\usepackage[colorlinks=true,linkcolor=blue!55!black,citecolor=blue!55!black,urlcolor=blue!55!black]{hyperref}
\usepackage[nameinlink,noabbrev]{cleveref}
\allowdisplaybreaks[2]
\numberwithin{equation}{section}
\newtheorem{theorem}{Theorem}[section]
\newtheorem{proposition}[theorem]{Proposition}
\newtheorem{lemma}[theorem]{Lemma}
\newtheorem{corollary}[theorem]{Corollary}
\theoremstyle{definition}
\newtheorem{definition}[theorem]{Definition}
\newtheorem{example}[theorem]{Example}
\theoremstyle{remark}
\newtheorem{remark}[theorem]{Remark}
\newcommand{\R}{\mathbb R}
\newcommand{\N}{\mathbb N}

\newcommand{\cG}{\mathcal G}

\newcommand{\cN}{\mathcal N}
\newcommand{\cB}{\mathcal B}
\newcommand{\osc}{\operatorname{osc}}
\newcommand{\supp}{\operatorname{supp}}
\newcommand{\TV}{\operatorname{TV}}

\newcommand{\atanh}{\operatorname{arctanh}}
\newcommand{\Fix}{\operatorname{Fix}}
\newcommand{\sym}{\operatorname{Sym}}
\newcommand{\norm}[1]{\left\lVert#1\right\rVert}

\newcommand{\dd}{\,\mathrm d}
\title{Kernel approximation and quantitative stability\protect\\
of Gibbs boundary laws}
\author{Farrukh Mukhamedov$^*$}
\address{Department of Mathematical Sciences, College of Science, United Arab Emirates University, Al Ain, UAE}
\thanks{$^*$Corresponding author, e-mail: {\tt  far75m@gmail.com; farrukh.m@uaeu.ac.ae}}
\date{}
\begin{document}
\maketitle
\begin{abstract}
In this paper, we provide quantitative constraints for the propagation of interaction-kernel and fixed-point residual errors to homogeneous Gibbs boundary laws in regular trees. Logarithmic normalization of a strictly positive continuous kernel on a compact metric spin space connects projective distance with an oscillation norm. In the Birkhoff contraction regime, a single estimate governs both kernel approximation and recursion error. Using precise connected-subtree density, this estimate is converted into total-variation and conditional prediction limits, including canonical conditioning on specified continuous coordinates. We provide verified residual constraints for positive quadrature, finite evaluation grids, and roundoff, together with a finite-sample prediction limitation for empirical interactions. We provide analytic continuation and a local validation requirement for nondegenerate laws. If all laws are nondegenerate, the solution set is finite and has a locally constant cardinality. The latent-variable Ising application retains one- and three-law regimes under tiny continuous perturbations, resulting in an explicit nonseparable first variation. In a representation application, we combine these estimates with a universal translation seed and a finite-network realization for compact families, distinguishing between universal-seed assertion and finite-net existence.
\end{abstract}

\section{Introduction}\label{sec:intro}

\subsection{The problem: approximating an interaction is not yet approximating a prediction}

A probability model based on an interaction kernel is often employed after its estimation or numerical representation. The empirical-interaction construction of Abdullaev, Herrera, Rozikov, and Velasco~\cite{Abdullaev2026} involves a dataset determining an interaction loss on surrounding latent parameters, followed by conditional predictions using Gibbs states. The mathematical object approximated in an implementation is a function of two variables, and the reported amount is an expectation based on an equilibrium probability measure. The interaction between these things is nonlinear and needs its own understanding.

For example, consider the compact spin space
$E=[0,1]\times\{-1,+1\}$. A symmetric interaction $L(t,s)$ gives the
edge weight
\[
 K_L\big((t,\sigma),(s,\tau)\big)
       =\exp\{\beta\sigma\tau L(t,s)\}.
\]
Suppose $L$ is replaced by $\widehat L$ and its equilibrium equation is
solved approximately, producing a candidate boundary field $\widehat u$.
For an observation event $C$ determined by finitely many spins, one would like to control
the change in $\mathbb E[\sigma_v\mid C]$. There are at least two
different errors: the interaction error
$\norm{\widehat L-L}_\infty$ and the error in solving the recursion for
$\widehat L$. Sampling and quadrature introduce further, identifiable
contributions. A small training or representation error alone does not
bound all of these errors. Nor does convergence of a fixed-point iteration
from several initial conditions establish that every equilibrium branch
has been found.

Removing an edge from a regular tree divides the remaining branches, making this issue easier to address. Conditional partition functions follow precise recursive equations. A homogeneous boundary rule with branching factor $k$ is $h=c(A_Gh)^k$, with $K_G=e^G$ and $$A_Gh(x)=\int K_G(x,y)h(y)\nu(\dd y).$$
\Cref{sec:cavity-derivation} uses finite-tree partition functions to derive this equation, which explains the exponent $k$ and normalization used in~\eqref{eq:boundary-law}. $h$ represents the contribution of a vertex's $k$ descendant branches after its parent edge is removed, not the single-site marginal density. The splitting Gibbs measure is then built in \cref{prop:gibbs}.

Two regimes need to be separated. In a projective contraction regime, the homogeneous boundary law is distinct and its condition number is determined by a contraction gap. Approximations for a specific branch or the whole solution set are necessary when many laws coexist outside of the regime. For $k\ge2$, the constant Ising interaction has one or three homogeneous laws away from its critical parameter, but becomes degenerate when criticality is reached.
This serves as the foundation for the individual contraction and continuation arguments that follow.

\subsection{Results and quantitative meaning}

In the paper, we use a nonempty compact metric space $E$, a full-support Borel probability measure $\nu$, and a continuous log kernel $G\in C(E^2)$.
The Hilbert projective distance may be identified with the oscillation norm using logarithmic coordinates $u=\log h$ and anchor $u(x_0)=0$. These coordinates eliminate the unnecessary scale of a boundary rule and convert multiplicative kernel errors to additive mistakes in $G$.

Let $\widetilde G\in C(E^2)$ and let $\widetilde u\in C(E)$ satisfy
$\widetilde u(x_0)=0$. Define
\[
 \delta=\norm{\widetilde G-G}_\infty,
 \qquad
 \rho=\norm{\widetilde u-\Psi_{\widetilde G}\widetilde u}_{\osc},
\]
where $\Psi$ is the normalized logarithmic recursion
in~\eqref{eq:log-map}. Write
$q_G=k\tanh(\Delta(G)/4)$, with the kernel cross-ratio
$\Delta$ defined in~\eqref{eq:diameter}. Our first comparison is
\begin{equation}\label{eq:intro-law-budget}
 q_G<1\quad\Longrightarrow\quad
 \norm{\widetilde u-u_G}_{\osc}
 \le\frac{\rho+2k\delta}{1-q_G},
\end{equation}
where $u_G$ is the unique law for $G$. Thus the reference model is
contractive, but the candidate need not be an exact fixed point, and
contraction of the approximate kernel need not be assumed.

In the same contraction regime, for symmetric kernels let
$\widehat p^\Lambda$ denote the finite-subtree
belief obtained by inserting $(\widetilde G,\widetilde u)$ into the
positive weight in~\eqref{eq:subtree-density}. If $\Lambda$ is finite,
nonempty and connected, then
\begin{equation}\label{eq:intro-measure-budget}
 \norm{\widehat p^\Lambda-\mu_{G,e^{u_G}}^\Lambda}_{\TV}
 \le\tanh\left\{\frac14\left[
 2m_\Lambda\delta+
 B_\Lambda\frac{\rho+2k\delta}{1-q_G}\right]\right\},
\end{equation}
where $m_\Lambda=|\Lambda|-1$ and
$B_\Lambda=((k-1)|\Lambda|+2)/k$. The conditional-expectation error
for observables in $[-1,1]$ is at most twice the right side, uniformly
over common positive-probability observation events. This uniformity is
obtained from a log-likelihood-ratio bound, rather than from a
total-variation bound followed by division by an observation probability.
Positive continuous densities also select conditional versions at every
prescribed continuous observation value. These statements are proved in
\cref{thm:stability,thm:local,prop:exact-conditioning}.

The remaining results explain how to supply the quantities in these
bounds and what survives without a global contraction gap. Positive
quadrature and continuity moduli give certified continuous-space residuals;
bounded empirical losses give a finite-sample prediction estimate.
Analytic implicit-function theory continues each nondegenerate law, and
compactness excludes additional laws when every reference law is
nondegenerate. A preconditioned contraction gives an explicit local
validation test, including for an unstable branch. For the spin-latent
model, these results preserve the complete one- or three-law count under
small continuous perturbations of a constant ferromagnetic interaction and
give its first response to a nonseparable perturbation.

\subsection{Comparison with earlier results}

The boundary-law interpretation and compact-spin integral recursions build
on Zachary~\cite{Zachary1983}, Georgii~\cite{Georgii2011}, and
\cite{EHR2013,Haydarov2018}. The projective contraction input is the
classical Birkhoff--Hopf theorem
\cite{Birkhoff1957,Bushell1973,LemmensNussbaum2014}.
Recent paper \cite{PardayevAbdullayev2026} apples the same
linear-operator contraction and power-map mechanism to a sufficient
uniqueness criterion for continuous-spin Ising boundary laws. In that
criterion one compares two inputs to a fixed recursion. In
\eqref{eq:intro-law-budget} we also change the kernel and retain a
nonzero fixed-point residual. The additional passage
\eqref{eq:intro-measure-budget} controls local and observed probabilities.
The latter passage uses the connected-subtree density and its boundary
exponents, not only the contraction theorem.

In \cite{Mukhamedov2026}, we proposed projective contraction, uniqueness, and spatial-mixing requirements for finite-height $p$-SOS models with inhomogeneous interactions. We consider a homogeneous recursion with a continuous kernel on a compact spin space. The comparison is between various kernels and approximate solutions, whereas the noncontractive reasoning applies all nondegenerate homogeneous rules to the whole continuous function space. The continuation theorem is based on conventional implicit-function theory. The addition of compactness ensures that local branches preserve a full solution count.

The representation part builds on the orbit viewpoint of Mukhamedova,
Tyukin and Mukhamedov~\cite{Orbit2027}, classical linear dynamics
\cite{BayartMatheron2009}, and neural density~\cite{Leshno1993}.
Our use of these inputs is to represent symmetric log-kernels and transfer
their approximation errors to equilibria and predictions. At a fixed
accuracy, one finite network for a compact family also follows directly
from a finite net and neural density. The universal seed has a different
quantifier: it is chosen before the target family and accuracy. We retain
both constructions and their limitations in \cref{sec:orbit}.

\subsection{Scope and organization}

The predictions shown here are based on specified Gibbs models. Their stability differs from predictive accuracy versus external classification or regression targets. Candidates with nonzero residuals create finite-subtree beliefs, which may not be consistent when the subtree evolves. In a coexistence regime, we consider homogeneous positive boundary laws and their splitting Gibbs measures, rather than all Dobrushin-Lanford-Ruelle Gibbs measures.

\Cref{sec:setup} derives the boundary-law recursion and proves compactness.
\Cref{sec:stability,sec:gibbs} establish the two comparison estimates.
\Cref{sec:orbit} treats orbit and finite-network realization.
\Cref{sec:continuation,sec:numerics} develop continuation, local validation,
and certified numerical residuals. \Cref{sec:applications} identifies the
empirical model, gives the sampling estimates, and proves robust coexistence.

\section{Positive kernels and normalized boundary laws}\label{sec:setup}

Throughout, $E$ is a nonempty compact metric space, $\nu$ is a Borel
probability measure with $\supp\nu=E$, $x_0\in E$ is fixed, and
$k\in\N=\{1,2,\ldots\}$. All functions and Banach spaces are real. Set
\[
 X_0=\{u\in C(E):u(x_0)=0\},\qquad
 \norm{u}_{\osc}=\sup_Eu-\inf_Eu.
\]
For $u\in X_0$,
\begin{equation}\label{eq:norm-equivalence}
 \norm{u}_\infty\le\norm{u}_{\osc}\le2\norm{u}_\infty.
\end{equation}
Indeed, $u(x_0)=0$ implies $\inf u\le0\le\sup u$, so
$\max\{\sup u,-\inf u\}\le\sup u-\inf u$; the opposite estimate
in~\eqref{eq:norm-equivalence} follows by bounding each extremum by
$\norm u_\infty$. Zero oscillation means that $u$ is constant, and
the anchor then forces $u=0$, so this is a norm on $X_0$.
The space $X_0$ is closed in $C(E)$ because evaluation at $x_0$ is
continuous. Completeness of $C(E)$ and the norm equivalence therefore
show that $(X_0,\norm{\cdot}_{\osc})$ is a Banach space.
For $G\in C(E\times E)$ define
\begin{align}
 K_G(x,y)&=e^{G(x,y)},\qquad
 (A_Gh)(x)=\int_E K_G(x,y)h(y)\nu(\dd y),\label{eq:operator}\\
 a_{G,u}(x)&=\int_E e^{G(x,y)+u(y)}\nu(\dd y),\label{eq:a}\\
 \Psi_G(u)(x)&=k\big[\log a_{G,u}(x)-\log a_{G,u}(x_0)\big].\label{eq:log-map}
\end{align}
The denominators and logarithms are well defined by strict positivity.

\subsection{Derivation from finite-tree partition functions}\label{sec:cavity-derivation}

The equation below expresses compatibility of contributions from descendant
branches. To see its probabilistic origin, temporarily assume that $G$ is
symmetric and consider the $(k+1)$-regular tree. Delete one edge and regard
one of its endpoints as a root of the remaining component. This root,
and every vertex viewed away from its parent, has exactly $k$ forward
neighbors. A \emph{cavity weight} at a vertex is a partial partition
function with the state at that vertex held fixed and the contribution
of the deleted parent edge omitted.

Take an identical continuous positive weight $b$ at each leaf of a
forward tree of depth $r$. Let $M_r(x)$ be its partition function when
the root has state $x$; the root variable is not integrated in this
definition. Thus $M_0(x)=b(x)$. For depth $r+1$, denote the child states
by $y_1,\ldots,y_k$. The child subtrees have disjoint vertex sets and
there are no edges between them. Their root-state-conditioned weights
therefore multiply, giving
\[
 \begin{split}
 M_{r+1}(x)
 &=\int_{E^k}\prod_{i=1}^k
       \big[K_G(x,y_i)M_r(y_i)\big]
                   \nu(\dd y_1)\cdots\nu(\dd y_k)\\
 &=\prod_{i=1}^k\int_E K_G(x,y_i)M_r(y_i)\nu(\dd y_i)
   =\big(A_GM_r(x)\big)^k.
 \end{split}
\]
The first equality is the definition of the partial partition function
after integrating all descendant variables. The second is the product
integration formula. All integrands are continuous, positive and bounded
on their finite compact domains, so these integrations and factorizations
are justified. This also proves inductively that every $M_r$ is positive
and continuous.

A positive scalar multiplying a boundary weight multiplies a finite-volume
partition function by a state-independent scalar, which cancels when its
probability density is normalized. We therefore remove the scale of each
cavity weight by setting $h_r(x)=M_r(x)/M_r(x_0)$. Since $A_G$ is linear,
the preceding recursion becomes
\[
 h_{r+1}(x)
 =\frac{(A_GM_r(x))^k}{(A_GM_r(x_0))^k}
 =\left[\frac{A_Gh_r(x)}{A_Gh_r(x_0)}\right]^k.
\]
A homogeneous boundary law is a stationary normalized cavity weight:
the same weight is used on every oriented edge, and integrating the
$k$ forward branches reproduces it up to scale. Its equation is thus
exactly~\eqref{eq:boundary-law}. In an unnormalized representation this
is $h=c(A_Gh)^k$; imposing $h(x_0)=1$ determines
$c=(A_Gh(x_0))^{-k}$. Conversely, a positive solution of this normalized
equation provides a stationary weight for the recursion. Taking logarithms
gives~\eqref{eq:log-map}, so the normalization and the logarithmic equation
describe the same compatibility problem.

The exponent is $k$, rather than $k+1$, because one neighbor has been
removed in forming a cavity component. At a vertex of the full regular
tree, all $k+1$ incident branches contribute. If $a=A_Gh$, the resulting
one-site density is proportional to $a(x)^{k+1}$ relative to $\nu$.
The boundary-law identity gives
$a(x)^{k+1}=a(x_0)^k h(x)a(x)$, agreeing with
\eqref{eq:stationary}. In particular $h$ itself is generally not a
one-site probability density.

Stationarity is the compatibility requirement to be studied, not an
assumption that every finite-depth sequence $(h_r)$ converges. Existence
of stationary weights is proved in \cref{thm:existence}; convergence from
arbitrary initial weights is proved under contraction in
\cref{thm:stability}. \Cref{prop:gibbs} verifies directly that a stationary
weight gives a consistent undirected Gibbs measure. The same normalized
operator equation is well-defined for nonsymmetric $G$, and will also be
used in that operator-theoretic setting.

\begin{definition}\label[definition]{def:law}
A normalized homogeneous boundary law for $G$ is a function
$h\in C(E)$ with $h>0$, $h(x_0)=1$, and
\begin{equation}\label{eq:boundary-law}
 h(x)=\left[\frac{A_Gh(x)}{A_Gh(x_0)}\right]^k.
\end{equation}
Equivalently $u=\log h\in X_0$ satisfies $u=\Psi_G(u)$.
We write $\cB(G)=\Fix\Psi_G$ for the set of logarithmic boundary laws.
\end{definition}

The same definitions make sense without symmetry of $G$. Symmetry will
be imposed when constructing the undirected Gibbs model in
\cref{sec:gibbs}. All existence, compactness, and stability results
preceding that construction apply to nonsymmetric kernels as well.

\subsection{Uniform bounds, existence, and compactness}

\begin{lemma}\label[lemma]{lem:compact-map}
Let
\[
 R_G=k\sup_{x,y\in E}|G(x,y)-G(x_0,y)|.
\]
For every $u\in X_0$,
\begin{align}
 \norm{\Psi_Gu}_\infty&\le R_G,\label{eq:radius}\\
 |\Psi_Gu(x)-\Psi_Gu(z)|
 &\le k\sup_{y\in E}|G(x,y)-G(z,y)|.\label{eq:modulus}
\end{align}
The map $\Psi_G:X_0\to X_0$ is continuous and has relatively compact
image in $C(E)$.
\end{lemma}
\begin{proof}
Fix $u\in X_0$ and $x,z\in E$, and set
$b(x,z)=\sup_{y\in E}|G(x,y)-G(z,y)|$. The pointwise inequalities
\[
 e^{-b(x,z)}e^{G(z,y)+u(y)}
 \le e^{G(x,y)+u(y)}
 \le e^{b(x,z)}e^{G(z,y)+u(y)}
\]
remain valid after integration against $\nu$. Since both integrals
are positive, division and then the increasing logarithm give
\[
 |\log a_{G,u}(x)-\log a_{G,u}(z)|\le b(x,z).
\]
The value subtracted at $x_0$ cancels in the difference
$\Psi_Gu(x)-\Psi_Gu(z)$, proving~\eqref{eq:modulus}. Taking
$z=x_0$ proves~\eqref{eq:radius}. These estimates do not depend on
the size of $u$. Also $\Psi_Gu(x_0)=0$, so the map takes values in
$X_0$.

Uniform continuity of $G$ on $E^2$ implies
$\sup_{d(x,z)\le\eta}b(x,z)\to0$ as $\eta\downarrow0$.
Consequently the entire image of $\Psi_G$ is uniformly bounded and
equicontinuous. The Arzel\`a--Ascoli theorem therefore makes its
closure compact in $C(E)$.

To verify continuity of the map, let $u,v\in X_0$ and put
$t=\norm{u-v}_\infty$. The same integrand comparison, now in the
input variable, gives
$e^{-t}a_{G,v}(x)\le a_{G,u}(x)\le e^ta_{G,v}(x)$ for every $x$.
Thus $|\log a_{G,u}(x)-\log a_{G,v}(x)|\le t$, and anchoring yields
\[
 \norm{\Psi_Gu-\Psi_Gv}_\infty\le2kt.
\]
In particular the map is continuous in the supremum norm, and also
in the equivalent oscillation norm on $X_0$.
\end{proof}

\begin{theorem}\label{thm:existence}
For every $G\in C(E^2)$, $\cB(G)$ is nonempty and compact in $C(E)$.
If $G_j\to G$ uniformly and $u_j\in\cB(G_j)$, then a subsequence of
$(u_j)$ converges uniformly to an element of $\cB(G)$.
Moreover, for every open set $U\subset X_0$ containing $\cB(G)$,
there is a neighborhood $V$ of $G$ in $C(E^2)$ such that
$\cB(\widetilde G)\subset U$ for all $\widetilde G\in V$.
\end{theorem}
\begin{proof}
Let $C_G=\{u\in X_0:\norm{u}_\infty\le R_G\}$. This is a
nonempty closed bounded convex subset of the Banach space $X_0$.
By \cref{lem:compact-map}, $\Psi_G(C_G)\subset C_G$, the map is
continuous, and its image has compact closure. Schauder's fixed-point
theorem therefore gives at least one fixed point in $C_G$. This
argument also covers $R_G=0$, when the invariant set is the singleton
$\{0\}$. Every fixed point belongs to $\Psi_G(X_0)$ and satisfies
the same radius bound. If fixed points converge uniformly, continuity
of $\Psi_G$ makes their limit a fixed point, so $\cB(G)$ is closed.
It is therefore a closed subset of the compact closure of
$\Psi_G(X_0)$, proving compactness.

Now let $G_j\to G$ uniformly and $u_j=\Psi_{G_j}u_j$. Write
$M=\sup_j\norm{G_j}_\infty<\infty$. The radius estimate gives
$\norm{u_j}_\infty\le2kM$. The kernels $G_j$ have a common
continuity modulus: given $\varepsilon>0$, the sufficiently late
terms differ from $G$ by less than $\varepsilon/3$, so uniform
continuity of $G$ controls those terms; the finitely many earlier
terms are controlled by the minimum of their individual continuity
radii. Applying~\eqref{eq:modulus} to the fixed-point identities
therefore gives equicontinuity of $(u_j)$. Arzel\`a--Ascoli supplies
a subsequence, still denoted by $u_j$, with $u_j\to u$ uniformly.
The limit belongs to $X_0$ because every $u_j(x_0)$ is zero.

The exponents $G_j(x,y)+u_j(y)$ converge uniformly on $E^2$ to
$G(x,y)+u(y)$ and remain in a common bounded interval. The exponential
is uniformly continuous on that interval; hence the corresponding
integrands, and then their integrals in $y$, converge uniformly in
$x$. All these integrals are at least $e^{-(1+2k)M}$, after increasing
$M$ if necessary to include $G$. Their logarithms therefore converge
uniformly as well. Passing to the limit in
$u_j=\Psi_{G_j}u_j$ gives $u=\Psi_Gu$, as required.

Finally let $U$ be open and contain $\cB(G)$. If the asserted
neighborhood of $G$ did not exist, for each $j$ one could select
$G_j$ with $\norm{G_j-G}_\infty<1/j$ and a law
$u_j\in\cB(G_j)\setminus U$. The just-proved subsequence property
would give $u_{j_\ell}\to u\in\cB(G)\subset U$. Openness of $U$
forces every sufficiently late $u_{j_\ell}$ to belong to $U$, a
contradiction. This proves the upper semicontinuity statement.
\end{proof}

\section{Quantitative stability in projective distance}\label{sec:stability}

For strictly positive continuous $h,g$ let
\[
 d_H(h,g)=\osc_E\log(h/g).
\]
This is a metric after identifying positive scalar multiples. On the
normalized cross-section $h(x_0)=1$, the map $h\mapsto\log h$ is an
isometry onto $(X_0,\norm{\cdot}_{\osc})$. Define the cross-ratio bound
\begin{equation}\label{eq:diameter}
 \Delta(G)=\max_{x,z,y,w\in E}
 \big[G(x,y)+G(z,w)-G(x,w)-G(z,y)\big],
 \quad \tau(G)=\tanh\frac{\Delta(G)}4.
\end{equation}
The maximum is nonnegative by taking $x=z$. Also
\begin{equation}\label{eq:diameter-cont}
 0\le\Delta(G)\le4\norm{G}_\infty,\qquad
 |\Delta(G)-\Delta(\widetilde G)|
 \le4\norm{G-\widetilde G}_\infty.
\end{equation}
The maximum exists because its four-point integrand is continuous on
the compact space $E^4$. Its absolute value is at most
$4\norm G_\infty$. Replacing $G$ by $\widetilde G$ changes each
of its four terms by at most $\norm{G-\widetilde G}_\infty$.
Taking maxima and using
$|\max f-\max g|\le\norm{f-g}_\infty$ proves the second bound.

\begin{lemma}\label[lemma]{lem:birkhoff}
For $u,v\in X_0$,
\begin{equation}\label{eq:contraction}
 \norm{\Psi_Gu-\Psi_Gv}_{\osc}
 \le q_G\norm{u-v}_{\osc},\qquad q_G=k\tau(G).
\end{equation}
\end{lemma}
\begin{proof}
Consider the closed cone $C(E)_+$ of nonnegative continuous functions.
The operator $A_G$ is bounded and linear: for example
$\norm{A_Gh}_\infty\le e^{\norm G_\infty}\norm h_\infty$.
It maps every nonzero member of this cone into a strictly positive
continuous function. Indeed, continuity and nonnegativity of a
nonzero $h$ give an open set on which $h>0$; full support of $\nu$
implies $\int h\dd\nu>0$, and
$A_Gh(x)\ge e^{-\norm G_\infty}\int h\dd\nu>0$ for every $x$.

For nonzero $h,g\in C(E)_+$ and $x,z\in E$, Tonelli's theorem gives
\begin{align*}
 A_Gh(x)A_Gg(z)
 &=\int_{E^2}K_G(x,y)K_G(z,w)h(y)g(w)\nu(\dd y)\nu(\dd w),\\
 A_Gg(x)A_Gh(z)
 &=\int_{E^2}K_G(x,w)K_G(z,y)h(y)g(w)\nu(\dd y)\nu(\dd w).
\end{align*}
The definition of $\Delta(G)$ says that the kernel product in the
first line is at most $e^{\Delta(G)}$ times the kernel product in
the second. Multiplication by $h(y)g(w)\ge0$ and integration show
\[
 \frac{A_Gh(x)/A_Gg(x)}{A_Gh(z)/A_Gg(z)}\le e^{\Delta(G)}.
\]
Taking logarithms and the supremum over $x,z$ proves
$d_H(A_Gh,A_Gg)\le\Delta(G)$. Thus the image of the nonzero
positive cone has finite projective diameter at most $\Delta(G)$.

The Birkhoff--Hopf contraction theorem for a positive linear operator
with projective diameter $D$ gives contraction coefficient at most
$\tanh(D/4)$; see
\cite{Birkhoff1957,Bushell1973,LemmensNussbaum2014}. Its hypotheses
apply to the operator and cone just described. Since $\tanh$ is
increasing, for strictly positive $h,g$ this yields
\[
 d_H(A_Gh,A_Gg)\le\tanh(\Delta(G)/4)d_H(h,g).
\]
Multiplying a function by a positive scalar adds a constant to its
logarithm and does not change projective distance. Likewise,
$d_H(f^k,g^k)=k\,d_H(f,g)$. Taking $h=e^u$ and $g=e^v$, and using
the normalized logarithmic form of the recursion, proves
\eqref{eq:contraction}. The argument also includes $\Delta(G)=0$,
when the normalized map has Lipschitz constant zero.
\end{proof}

\begin{lemma}\label[lemma]{lem:perturb-map}
If $\delta=\norm{\widetilde G-G}_\infty$, then for every $u\in X_0$,
\begin{equation}\label{eq:map-error}
 \norm{\Psi_{\widetilde G}u-\Psi_Gu}_{\osc}\le2k\delta.
\end{equation}
\end{lemma}
\begin{proof}
The assumption on the log-kernels means
$G(x,y)-\delta\le\widetilde G(x,y)\le G(x,y)+\delta$ at every
$(x,y)$. Exponentiating, multiplying by $e^{u(y)}$, and integrating
gives
\[
 e^{-\delta}a_{G,u}(x)\le a_{\widetilde G,u}(x)
                         \le e^{\delta}a_{G,u}(x).
\]
Define $b(x)=\log a_{\widetilde G,u}(x)-\log a_{G,u}(x)$.
The preceding inequalities imply $-\delta\le b(x)\le\delta$,
so $\osc_E b\le2\delta$. Direct subtraction in~\eqref{eq:log-map}
now gives
\[
 (\Psi_{\widetilde G}u-\Psi_Gu)(x)=k[b(x)-b(x_0)].
\]
Subtracting a constant leaves oscillation unchanged, and therefore
$\norm{\Psi_{\widetilde G}u-\Psi_Gu}_{\osc}
=k\osc_E b\le2k\delta$. In particular, the two normalizing values
do not cause a further factor of two in this norm.
\end{proof}

\begin{theorem}\label{thm:stability}
Assume $q_G<1$. Then $\cB(G)=\{u_G\}$, and every iteration
$u^{(r+1)}=\Psi_Gu^{(r)}$ converges to $u_G$, with
\begin{equation}\label{eq:iteration}
 \norm{u^{(r)}-u_G}_{\osc}
 \le q_G^r\norm{u^{(0)}-u_G}_{\osc}.
\end{equation}
Let $\widetilde G\in C(E^2)$, $\delta=\norm{\widetilde G-G}_\infty$,
and $\widetilde u\in X_0$. If
\[
 \rho=\norm{\widetilde u-\Psi_{\widetilde G}\widetilde u}_{\osc},
\]
then
\begin{equation}\label{eq:main-stability}
{\quad
 \norm{\widetilde u-u_G}_{\osc}
 \le\frac{\rho+2k\delta}{1-q_G}.
 \quad}
\end{equation}
In particular, every $\widetilde u\in\cB(\widetilde G)$ satisfies this
bound with $\rho=0$, even if contraction for $\widetilde G$ has not
been established.
\end{theorem}
\begin{proof}
The space $(X_0,\norm\cdot_{\osc})$ is complete by
\eqref{eq:norm-equivalence}, and \cref{lem:birkhoff} makes $\Psi_G$
a self-map with Lipschitz constant $q_G<1$. The Banach contraction
theorem supplies a unique fixed point $u_G$ and convergence of the
iteration from every $u^{(0)}\in X_0$. Applying the contraction
inequality to $u^{(r)}$ and $u_G$, and inducting on $r$, gives
$\norm{u^{(r)}-u_G}_{\osc}
\le q_G^r\norm{u^{(0)}-u_G}_{\osc}$.

For an arbitrary candidate $\widetilde u$, decompose its error as
\begin{align*}
 \widetilde u-u_G
 ={}&\big(\widetilde u-\Psi_{\widetilde G}\widetilde u\big)
   +\big(\Psi_{\widetilde G}\widetilde u-\Psi_G\widetilde u\big)\\
   &+\big(\Psi_G\widetilde u-\Psi_Gu_G\big),
\end{align*}
where the final equality uses $u_G=\Psi_Gu_G$. The three terms have
oscillation norms at most $\rho$, $2k\delta$, and
$q_G\norm{\widetilde u-u_G}_{\osc}$, respectively, by the residual
definition, \cref{lem:perturb-map}, and \cref{lem:birkhoff}. Hence
\[
 (1-q_G)\norm{\widetilde u-u_G}_{\osc}\le\rho+2k\delta.
\]
The coefficient on the left is positive, so division gives
\eqref{eq:main-stability}. If the candidate is an exact law of
$\widetilde G$, its residual is zero. Existence of such laws follows
from \cref{thm:existence}, and the comparison uses contraction only
of the reference map $\Psi_G$, not of $\Psi_{\widetilde G}$.
\end{proof}

\begin{remark}\label{rem:scalar}
Adding a constant to $G$ leaves $\Psi_G$ unchanged. Hence $\delta$ in
\eqref{eq:main-stability} can be replaced by
$\inf_{c\in\R}\norm{\widetilde G-G-c}_\infty$.
The condition $k\tanh\norm{G}_\infty<1$ is sufficient for $q_G<1$,
but using the cross-ratio quantity can be substantially sharper.
For $k=1$, every continuous $G$ on a compact $E^2$ has $q_G<1$.
\end{remark}

\section{Splitting Gibbs measures and local predictions}\label{sec:gibbs}

From now on, in measure-theoretic statements, assume
\begin{equation}\label{eq:symmetric}
 G(x,y)=G(y,x).
\end{equation}
Let $\mathbb T_{k+1}=(V,\mathcal E)$ be the countably infinite
$(k+1)$-regular tree. The interaction energy on an edge is $-G$;
the inverse temperature, if present, is included in $G$.
The reference measure is $\nu^V$. A splitting Gibbs measure here means
the homogeneous tree-indexed Markov measure constructed below.

\begin{proposition}\label[proposition]{prop:gibbs}
Let $u\in\cB(G)$, $h=e^u$, and $a=A_Gh$. Set
\begin{align}
 P_{G,h}(x,\dd y)&=\frac{e^{G(x,y)}h(y)}{a(x)}\nu(\dd y),\label{eq:transition}\\
 \pi_{G,h}(\dd x)&=
 \frac{h(x)a(x)}{\int_E h(z)a(z)\nu(\dd z)}\nu(\dd x).\label{eq:stationary}
\end{align}
The root distribution $\pi_{G,h}$ and transition kernel $P_{G,h}$
define a root-independent homogeneous splitting Gibbs measure
$\mu_{G,h}$ on $E^V$. Distinct normalized boundary laws give distinct
such measures.
For a finite nonempty connected subtree $\Lambda$, write
$d_\Lambda(v)$ for the internal degree and put
\begin{equation}\label{eq:boundary-exponents}
 b_v=\frac{k+1-d_\Lambda(v)}k,\qquad
 B_\Lambda=\sum_{v\in\Lambda}b_v
 =\frac{(k-1)|\Lambda|+2}{k}.
\end{equation}
Then
\begin{equation}\label{eq:subtree-density}
 \frac{\dd\mu_{G,h}^\Lambda}{\dd\nu^\Lambda}(x_\Lambda)
 =\frac1{Z_{G,h}^\Lambda}
 \exp\left\{\sum_{\{v,w\}\in\mathcal E_\Lambda}G(x_v,x_w)
                 +\sum_{v\in\Lambda}b_vu(x_v)\right\}.
\end{equation}
\end{proposition}
\begin{proof}
Write $c_h=\int_E h(x)a(x)\nu(\dd x)$. Compactness and strict
positivity imply $0<c_h<\infty$. The denominator $a(x)$ is also
strictly positive, and integration of~\eqref{eq:transition} in $y$
gives one; thus $P_{G,h}$ is a probability kernel. Its density is
jointly continuous. Similarly,~\eqref{eq:stationary} is a probability
measure with a strictly positive continuous density. Symmetry of $G$
gives the detailed-balance identity
\begin{equation}\label{eq:detailed-balance-proof}
 \pi_{G,h}(\dd x)P_{G,h}(x,\dd y)
 =\frac{e^{G(x,y)}h(x)h(y)}{c_h}\nu(\dd x)\nu(\dd y)
 =\pi_{G,h}(\dd y)P_{G,h}(y,\dd x).
\end{equation}
Integrating in $x$ shows that $\pi_{G,h}$ is stationary for $P_{G,h}$.

Fix a root $o$. On each finite subtree containing $o$, orient edges
away from $o$, put distribution $\pi_{G,h}$ at $o$, and use one
factor $P_{G,h}(x_v,\dd x_w)$ for each oriented edge $v\to w$.
The result has total mass one: integrate the leaf variables first
and continue inward, using that each transition has mass one.
The same leaf-integration argument proves consistency as rooted
subtrees increase. Arbitrary finite vertex sets are contained in such
a subtree, so marginalization specifies consistent finite-dimensional
distributions on all finite sets. Since $E$ is compact metric, it is
a standard Borel space, and Kolmogorov extension gives a probability
measure on the countable product $E^V$.

Changing the root across one edge reverses only that edge in any
finite subtree containing both roots. The root and transition factors
on that edge agree by~\eqref{eq:detailed-balance-proof}; the other
factors are unchanged. Moving along the finite path between two roots
therefore leaves all finite-dimensional distributions unchanged.
This proves root independence. The same factors at every vertex and
edge give homogeneity of the resulting tree-indexed Markov measure.

Now choose a root in the finite connected subtree $\Lambda$ and
multiply its root density and internal transition densities. A nonroot
vertex receives one factor $h(x_v)$ from its incoming transition and
a factor $a(x_v)^{-1}$ for each child in $\Lambda$. The root instead
contributes $h(x_v)a(x_v)$ from $\pi$, followed by the denominators
for all its children. In both cases the resulting vertex factor is
$h(x_v)a(x_v)^{1-d_\Lambda(v)}$. Thus, up to a constant independent
of $x_\Lambda$, the density is
\[
 \prod_{\{v,w\}\in\mathcal E_\Lambda}e^{G(x_v,x_w)}
 \prod_{v\in\Lambda}h(x_v)a(x_v)^{1-d_\Lambda(v)}.
\]
The boundary-law identity is equivalent to
$a(x)=a(x_0)h(x)^{1/k}$. Substitution turns the vertex power into
$h(x_v)^{1+(1-d_\Lambda(v))/k}=h(x_v)^{b_v}$; all powers of
$a(x_0)$ are absorbed into the normalizing constant. This proves
\eqref{eq:subtree-density}, including the singleton case. Because
a finite tree with $|\Lambda|$ vertices has $|\Lambda|-1$ edges,
\[
 \sum_{v\in\Lambda}b_v
 =\frac{(k+1)|\Lambda|-\sum_vd_\Lambda(v)}{k}
 =\frac{(k+1)|\Lambda|-2(|\Lambda|-1)}k,
\]
which is~\eqref{eq:boundary-exponents}.

We verify the Gibbs property for conditioning on the full exterior,
not just on a finite neighboring layer. For a finite nonempty set
$A\subset V$, let $\partial A$ be its external neighbors and write
\[
 \gamma_A(\dd x_A\mid x_{A^c})
 \ \propto\
 \exp\left\{\sum_{\substack{\{v,w\}\in\mathcal E\\
                         \{v,w\}\cap A\ne\varnothing}}
                   G(x_v,x_w)\right\}\nu^A(\dd x_A).
\]
Only the coordinates in $A\cup\partial A$ occur in this expression;
the normalization is finite and positive. Given an arbitrary finite
$F\subset A^c$, choose a finite connected subtree $H$ containing
$A\cup\partial A\cup F$. Every $v\in A$ has all its $k+1$
neighbors in $H$, hence $b_v=0$ in the density
\eqref{eq:subtree-density} for $H$. Conditioning that finite positive
density on $x_{H\setminus A}$ cancels the terms supported outside
$A$, leaving precisely $\gamma_A$. Consequently, for every bounded
measurable $f$ on $E^A$ and bounded measurable cylinder function $g$
depending on $F$,
\[
 \int f(x_A)g(x_{A^c})\dd\mu_{G,h}
 =\int (\gamma_Af)(x_{A^c})g(x_{A^c})\dd\mu_{G,h}.
\]
A monotone-class argument extends this identity from exterior cylinder
functions to all bounded functions measurable with respect to the
exterior sigma-field. It is exactly the finite-volume DLR identity.
The argument covers disconnected $A$ as well. In particular, for
$A=\{v\}$ the conditional density is proportional to
$\prod_{w\sim v}e^{G(x_v,x_w)}$. Equivalently, direct Markov
multiplication gives the cancelling prefactor
$h(x_v)a(x_v)^{-k}=a(x_0)^{-k}$.

Finally, suppose two normalized laws $h$ and $g$ give the same measure.
Their one-edge densities in~\eqref{eq:detailed-balance-proof} agree
$\nu^2$-almost everywhere. A continuous function that vanishes
$\nu^2$-almost everywhere vanishes everywhere: any nonzero value
would have a neighborhood containing an open rectangle of positive
$\nu^2$-measure, since $\nu$ has full support. Cancelling the common
positive kernel therefore gives
$h(x)h(y)/c_h=g(x)g(y)/c_g$ for every $x,y$. At $(x_0,x_0)$,
normalization implies $c_h=c_g$; then setting $y=x_0$ gives $h=g$.
This proves injectivity of the construction.
\end{proof}

\begin{lemma}\label[lemma]{lem:TV}
Let $p$ and $\widetilde p$ be normalized densities obtained from
positive weights $w$ and $\widetilde w$ with respect to the same
measure. If $\osc\log(\widetilde w/w)\le\Omega$, then
\begin{equation}\label{eq:TV-osc}
 \norm{\widetilde p-p}_{\TV}\le\tanh(\Omega/4),
 \qquad \norm{\widetilde p-p}_{\TV}:=\sup_A|\widetilde p(A)-p(A)|.
\end{equation}
The same bound holds after both probabilities are conditioned on any
common event of positive probability.
\end{lemma}
\begin{proof}
It suffices to treat finite $\Omega$, since the bound for
$\Omega=+\infty$ is the trivial inequality $\norm{\widetilde p-p}_{\TV}\le1$.
Write $r=\widetilde p/p$, defined almost everywhere with respect to
$p$. Normalization of the two weights changes their ratio only by a
positive constant, so $\osc\log r\le\Omega$. The finite-oscillation
assumption and $\int r\dd p=1$ imply that
\[
 0<m:=\operatorname*{ess\,inf}r\le1\le
 M:=\operatorname*{ess\,sup}r<\infty,
 \qquad M/m\le e^\Omega.
\]
If $m=1$ or $M=1$, the equality $\int r\dd p=1$ forces $r=1$
almost everywhere, and there is nothing to prove. Otherwise
$m<1<M$. Since the signed measure $\widetilde p-p$ has total mass
zero, its positive mass is its total-variation distance in the
convention of the statement. The density of its positive part is
$(r-1)_+$, and therefore
\[
 \norm{\widetilde p-p}_{\TV}=\int(r-1)_+\dd p.
\]
For $t\in[m,M]$, convexity puts $(t-1)_+$ below the chord joining
its endpoint values $0$ and $M-1$:
\[
 (t-1)_+\le\frac{M-1}{M-m}(t-m).
\]
Integrating and using $\int r\dd p=1$ gives
$\norm{\widetilde p-p}_{\TV}\le(M-1)(1-m)/(M-m)$.
Set $R=M/m>1$. The last expression can be rewritten as
\[
 \frac{R+1-Rm-m^{-1}}{R-1}
 \le\frac{R+1-2\sqrt R}{R-1}
 =\frac{\sqrt R-1}{\sqrt R+1},
\]
where the inequality is $Rm+m^{-1}\ge2\sqrt R$. Since
$R\le e^\Omega$ and the final ratio is increasing in $R$, this is
at most $(e^{\Omega/2}-1)/(e^{\Omega/2}+1)=\tanh(\Omega/4)$.

Let $C$ be a measurable event of positive probability for both
measures. The conditioned probabilities are obtained by restricting
the original weights to $C$ and normalizing there. Their weight ratio
on $C$ is still $\widetilde w/w$; restriction cannot enlarge its
logarithmic oscillation. Applying the proved bound on the restricted
measure space gives the same estimate. No division by a small
probability of $C$ is needed, because the hypothesis controls the
likelihood ratio before either normalization.
\end{proof}

\begin{theorem}\label{thm:local}
Let $G,\widetilde G$ be continuous symmetric log-kernels,
$u\in\cB(G)$, and $\widetilde u\in\cB(\widetilde G)$. Set
$\delta=\norm{\widetilde G-G}_\infty$ and
$D=\norm{\widetilde u-u}_{\osc}$. Let $\Lambda$ be a finite nonempty
connected subtree and put $m_\Lambda=|\Lambda|-1$. Then
\begin{equation}\label{eq:local-TV}
 \norm{\mu_{\widetilde G,e^{\widetilde u}}^\Lambda
              -\mu_{G,e^u}^\Lambda}_{\TV}
 \le\tanh\left(\frac{2m_\Lambda\delta+B_\Lambda D}{4}\right).
\end{equation}
For a common observation event $C$ depending on $\Lambda$, with positive
probability, and any measurable $f:E^\Lambda\to[-1,1]$,
\begin{equation}\label{eq:conditional}
 \left|\mathbb E_{\widetilde\mu}[f\mid C]
              -\mathbb E_\mu[f\mid C]\right|
 \le2\tanh\left(\frac{2m_\Lambda\delta+B_\Lambda D}{4}\right).
\end{equation}
Both estimates remain valid if $\widetilde u\in X_0$ is arbitrary and
the approximate finite-subtree distribution is defined by normalizing
the right side of~\eqref{eq:subtree-density} with
$(\widetilde G,\widetilde u)$.
\end{theorem}
\begin{proof}
Denote the two unnormalized weights in~\eqref{eq:subtree-density}
by $w$ and $\widetilde w$. Their logarithmic ratio is
\[
 F_\Lambda(x_\Lambda)
 =\sum_{\{v,w\}\in\mathcal E_\Lambda}
       (\widetilde G-G)(x_v,x_w)
  +\sum_{v\in\Lambda}b_v(\widetilde u-u)(x_v).
\]
For any bounded functions, oscillation of a sum is at most the sum
of oscillations. Each edge summand takes values in $[-\delta,\delta]$
and has oscillation at most $2\delta$. Moreover
$d_\Lambda(v)\le k+1$, since $\Lambda$ is a subtree of the ambient
$(k+1)$-regular tree; hence $b_v\ge0$. The oscillation of the vertex
summand is at most $b_vD$. The subtree has exactly $m_\Lambda$
internal edges, so
\[
 \osc_{E^\Lambda}F_\Lambda
 \le2m_\Lambda\delta+\sum_{v\in\Lambda}b_vD
 =2m_\Lambda\delta+B_\Lambda D.
\]
The normalized weights are the stated marginal distributions by
\cref{prop:gibbs}. Applying \cref{lem:TV} gives
\eqref{eq:local-TV}; applying its conditioned form on $C$ gives the
same bound for the conditional distributions.

For probability measures $p,q$ and a measurable $f$ taking values
in $[-1,1]$, the function $(f+1)/2$ takes values in $[0,1]$.
The variational characterization of total variation, or integration
of its level sets, gives
$|\int (f+1)/2\dd(p-q)|\le\norm{p-q}_{\TV}$. The constant part
integrates to zero, and multiplying by two proves
$|\int f\dd(p-q)|\le2\norm{p-q}_{\TV}$. This proves
\eqref{eq:conditional}.

If $\widetilde u$ is merely a continuous anchored candidate, its
finite-subtree weight is still positive, continuous and integrable,
so it defines a normalized probability density. The displayed
oscillation estimate and the likelihood-ratio argument use no
fixed-point identity for that candidate. They therefore prove the
same inequalities for these approximate beliefs, without asserting
that beliefs from different subtrees are mutually consistent.
\end{proof}

\begin{corollary}\label[corollary]{cor:budget}
If $q_G<1$ and $\widetilde u$ has residual $\rho$ for
$\widetilde G$, the right side of~\eqref{eq:conditional} is bounded by
\begin{equation}\label{eq:budget}
 2\tanh\left\{\frac14\left[
 2m_\Lambda\delta+
 B_\Lambda\frac{\rho+2k\delta}{1-q_G}\right]\right\}.
\end{equation}
\end{corollary}
\begin{proof}
Use the symmetric-kernel and finite-subtree setting of
\cref{thm:local}, taking the reference law to be the unique $u_G$
given by \cref{thm:stability}. That theorem applies to the candidate
$\widetilde u$ and gives
$D=\norm{\widetilde u-u_G}_{\osc}
\le(\rho+2k\delta)/(1-q_G)$. Because $B_\Lambda\ge0$, substitution
in the oscillation bound of \cref{thm:local} preserves the inequality.
The function $t\mapsto2\tanh(t/4)$ is increasing for $t\ge0$;
applying it gives precisely~\eqref{eq:budget}. For a nonzero residual
the approximate expectation is that of the finite-subtree belief
specified in \cref{thm:local}; when the residual vanishes it is the
marginal of the corresponding splitting Gibbs measure.
\end{proof}

\begin{remark}
The conditional bound has no inverse probability of $C$: it follows
from a uniform likelihood-ratio estimate on the whole finite subtree.
For latent binary-spin models it applies to any consistent finite set
of observed spins, since such events have positive probability.
Exact conditioning on continuous coordinates is treated using the
canonical densities in \cref{prop:exact-conditioning} below.
For an arbitrary approximate $\widetilde u$, the normalized subtree
densities need not be mutually consistent as $\Lambda$ changes; the
residual certificate controls these local beliefs, but they define an
infinite-volume Gibbs measure only when the boundary-law equation is
satisfied.
\end{remark}

\begin{proposition}\label[proposition]{prop:exact-conditioning}
Use the assumptions and notation of \cref{thm:local}. Let
$O\subsetneq\Lambda$ be a set of observed vertices, put
$U=\Lambda\setminus O$, and denote by $w_{G,u}^\Lambda$ the
unnormalized positive weight in~\eqref{eq:subtree-density}. For every
$z\in E^O$ define the probability density on $E^U$
\begin{equation}\label{eq:exact-conditional-density}
 p_{G,u}^{U\mid O=z}(x_U)=
 \frac{w_{G,u}^\Lambda(x_U,z)}
 {\displaystyle\int_{E^U}w_{G,u}^\Lambda(y_U,z)\nu^U(\dd y_U)}.
\end{equation}
These densities give a version of the regular conditional distribution
of $x_U$ given $x_O$, defined at every $z$ and continuous in $z$ in
total variation. Let
\[
 e_U=\#\{e\in\mathcal E_\Lambda:e\cap U\ne\varnothing\},
 \qquad B_U=\sum_{v\in U}b_v.
\]
Then
\begin{equation}\label{eq:exact-conditional-TV}
 \sup_{z\in E^O}
 \norm{p_{\widetilde G,\widetilde u}^{U\mid O=z}
                  -p_{G,u}^{U\mid O=z}}_{\TV}
 \le\tanh\left(\frac{2e_U\delta+B_U D}{4}\right).
\end{equation}
For conditional expectations of measurable observables with values in
$[-1,1]$, the right side is multiplied by two.
The assertions also hold for the approximate finite-subtree beliefs of
\cref{thm:local}.
\end{proposition}
\begin{proof}
Write $w(x_U,z)=w_{G,u}^\Lambda(x_U,z)$ and
$Z(z)=\int_{E^U}w(y_U,z)\nu^U(\dd y_U)$. Continuity and strict
positivity on the compact product give constants $0<m\le M<\infty$
with $m\le w\le M$; because $\nu^U$ is a probability measure,
$m\le Z(z)\le M$ for every $z$. Thus the formula in the statement
defines a probability density at every observation value.

For a fixed $z'$, set
$\varepsilon(z,z')=\sup_{x_U}|w(x_U,z)-w(x_U,z')|$.
Uniform continuity implies $\varepsilon(z,z')\to0$ as $z\to z'$,
and integration gives $|Z(z)-Z(z')|\le\varepsilon(z,z')$. Therefore
\[
 \sup_{x_U}\left|\frac{w(x_U,z)}{Z(z)}-
                       \frac{w(x_U,z')}{Z(z')}\right|
 \le\frac{\varepsilon(z,z')}{m}
       +\frac{M\varepsilon(z,z')}{m^2}.
\]
This proves uniform convergence of the conditional densities as
$z\to z'$, hence their convergence in total variation. It also proves
Borel measurability of the resulting probability kernel.

To identify it as a regular conditional distribution, let
$Z_\Lambda=\int_{E^O}Z(z)\nu^O(\dd z)$. The marginal density of
$x_O$ is $Z(z)/Z_\Lambda$. For Borel sets $A\subset E^U$ and
$C\subset E^O$, Fubini's theorem gives
\begin{align*}
 &\int_C\left[\int_A\frac{w(x_U,z)}{Z(z)}\nu^U(\dd x_U)\right]
             \frac{Z(z)}{Z_\Lambda}\nu^O(\dd z)\\
 &\hspace{2em}=
 \frac1{Z_\Lambda}\int_{A\times C}w(x_U,z)
                           \nu^U(\dd x_U)\nu^O(\dd z)
 =\mu_{G,e^u}^\Lambda(A\times C).
\end{align*}
This is the defining conditional-distribution identity. Formula
\eqref{eq:exact-conditional-density} chooses its continuous version
even at observation values having zero probability.

To compare the two versions, fix the same $z$ for both weights.
The vertex summands indexed by $O$, and edge summands whose endpoints
both lie in $O$, are constant in $x_U$. They disappear from the
oscillation of the log-weight ratio. Each remaining edge contributes
at most $2\delta$ and each free vertex at most $b_vD$, giving
$2e_U\delta+B_UD$ uniformly in $z$. Here the $b_v$ are those of the
original subtree $\Lambda$; they are not recomputed after observation.
Applying \cref{lem:TV} on $E^U$ proves
\eqref{eq:exact-conditional-TV}. The expectation bound follows from
the $[-1,1]$ variational estimate proved in \cref{thm:local}.
All steps use only the positive finite-subtree weights, and hence
remain valid for the approximate beliefs described there.
\end{proof}

\section{Orbit approximation and a finite-network realization}\label{sec:orbit}

For the approximation results assume additionally that $E$ is a compact
subset of $\R^d$. Write $D=E\times E\subset\R^{2d}$, fix
$b\in\R^{2d}\setminus\{0\}$, and let
\[
 (SF)(z)=F(z+b),\qquad
 (\sym f)(x,y)=\tfrac12[f(x,y)+f(y,x)].
\]
Symmetrization is a norm-one projection from $C(D)$ onto
$C_{\mathrm{sym}}(D)$. For a seed $F$ define its symmetric readouts by
\begin{equation}\label{eq:readout}
 G_n^F=\sym\big((S^nF)|_D\big),\qquad n\ge0.
\end{equation}
These readouts are continuous and symmetric, so exponentiation always
produces a strictly positive symmetric interaction kernel.

\begin{lemma}\cite{Orbit2027}\label[lemma]{lem:universal}
There exists $F\in C(\R^{2d})$ such that, for every compact
$Q\subset\R^{2d}$, every $g\in C(Q)$, every $\varepsilon>0$, and every
$N\in\N$, some $n\ge N$ satisfies
\[
 \norm{(S^nF)|_Q-g}_{C(Q)}<\varepsilon.
\]
In particular, the tail of $(G_n^F)$ is dense in
$C_{\mathrm{sym}}(D)$ for every starting index.
For any continuous nonpolynomial activation $\varphi$, this $F$ lies
in the compact--open closure of finite one-hidden-layer
$\varphi$-networks on $\R^{2d}$.
\end{lemma}

\begin{theorem}\label{thm:orbit-main}
Fix a seed $F$ as in \cref{lem:universal}. Let
$G\in C_{\mathrm{sym}}(D)$ and $q_G<1$. There exist increasing
indices $n_j$ such that $G_{n_j}^F\to G$ uniformly. For all
sufficiently large $j$, $G_{n_j}^F$ has a unique normalized boundary
law $u_j$, and
\begin{equation}\label{eq:orbit-law}
 \norm{u_j-u_G}_{\osc}
 \le\frac{2k}{1-q_G}\norm{G_{n_j}^F-G}_\infty.
\end{equation}
For every fixed finite connected subtree $\Lambda$,
\[
 \mu_{G_{n_j}^F,e^{u_j}}^\Lambda
 \longrightarrow\mu_{G,e^{u_G}}^\Lambda
 \quad\text{in total variation}.
\]
The conditional predictions in~\eqref{eq:conditional} converge as well.
The same sequence of measures converges weakly on $E^V$.
\end{theorem}
\begin{proof}
Apply \cref{lem:universal} successively with target $G$ on $D$,
accuracy $1/j$, and starting index greater than the preceding selected
index. Since symmetrization is a contraction and $G$ is symmetric,
this gives strictly increasing $n_j$ such that
\[
 \delta_j:=\norm{G_{n_j}^F-G}_\infty<1/j.
\]
The diameter comparison~\eqref{eq:diameter-cont} implies
$|\Delta(G_{n_j}^F)-\Delta(G)|\le4\delta_j$. Continuity of
$t\mapsto k\tanh(t/4)$ gives $q_{G_{n_j}^F}\to q_G<1$.
Thus the readout kernels are strictly contractive for all sufficiently
large $j$ and have unique normalized laws by \cref{thm:stability}.
For any omitted finite initial segment, existence follows from
\cref{thm:existence} and a law may be chosen arbitrarily; its choice
does not affect any convergence assertion.

Each chosen $u_j$ is an exact law for its readout, so its residual is
zero. Apply~\eqref{eq:main-stability} with $G$ as the contractive
reference kernel. This proves~\eqref{eq:orbit-law} and gives
$D_j:=\norm{u_j-u_G}_{\osc}\to0$. For a fixed finite connected
subtree $\Lambda$, \cref{thm:local} now gives
\[
 \norm{\mu_{G_{n_j}^F,e^{u_j}}^\Lambda
             -\mu_{G,e^{u_G}}^\Lambda}_{\TV}
 \le\tanh\left(\frac{2m_\Lambda\delta_j+B_\Lambda D_j}{4}\right)
 \longrightarrow0.
\]
The conditional-expectation estimate is bounded by twice this
quantity, by~\eqref{eq:conditional}. A fixed observation event with
positive probability for the limiting marginal also has positive
probability for every approximating marginal: all these densities
are strictly positive relative to the same measure $\nu^\Lambda$.
Thus the conditional comparisons are well defined.

To pass to arbitrary finite-dimensional marginals, take any finite
$A\subset V$ and choose a finite connected subtree $\Lambda$
containing $A$; the union of the finitely many tree paths joining
vertices of $A$ is such a subtree. Coordinate projection cannot
increase total variation, because the inverse image of a measurable
set is measurable. Hence the marginals on $A$ converge as well.

For completeness, enumerate the countable vertex set as
$V=\{v_1,v_2,\ldots\}$. The product is compact and metrizable by
\[
 d_*(x,y)=\sum_{i\ge1}2^{-i}\min\{1,d_E(x_{v_i},y_{v_i})\}.
\]
Given $f\in C(E^V)$, define $f_\ell$ by retaining its first $\ell$
coordinates and replacing all other coordinates by the fixed spin
$x_0$. Then $f_\ell$ is a continuous cylinder function and
$\norm{f_\ell-f}_\infty\to0$: the replacement changes $d_*$ by
at most $\sum_{i>\ell}2^{-i}$, and $f$ is uniformly continuous on
the compact product. For each fixed $\ell$, finite-dimensional
total-variation convergence gives convergence of the integrals of
$f_\ell$. The difference of the integrals of $f$ is bounded by
$2\norm{f-f_\ell}_\infty$ plus that cylinder-integral difference.
First letting $j\to\infty$ and then $\ell\to\infty$ proves weak
convergence on $E^V$.
\end{proof}

The next result makes the finite-network quantifiers explicit. Denote
by $\cN_\varphi(\R^{2d})$ the functions
\[
 z\longmapsto\sum_{i=1}^Wc_i\varphi(a_i\cdot z+b_i),
 \qquad W<\infty.
\]
For a compact family $\cG\subset C_{\mathrm{sym}}(D)$ let
$N(\cG,r)$ be the minimum number of open sup-norm balls of radius $r$,
with centers in $\cG$, that cover it.

\begin{theorem}\label{thm:finite-network}
Let $\cG\subset C_{\mathrm{sym}}(D)$ be nonempty and compact, and assume
\begin{equation}\label{eq:uniform-gap}
 q_*:=\max_{G\in\cG}k\tau(G)<1.
\end{equation}
Put $\Delta_*:=\max_{G\in\cG}\Delta(G)$ and define
\begin{equation}\label{eq:family-tolerance}
 \varepsilon_*=
 \begin{cases}
  +\infty,&k=1,\\
  \atanh(1/k)-\Delta_*/4,&k\ge2.
 \end{cases}
\end{equation}
Then $\varepsilon_*>0$.
Fix a continuous nonpolynomial activation $\varphi$ and a universal
seed $F$ from \cref{lem:universal}. For every
$0<\varepsilon<\varepsilon_*$, there are distinct addresses
$n_1,\ldots,n_s$ and one finite network
$N_\varepsilon\in\cN_\varphi(\R^{2d})$, with
\[
 s\le N(\cG,\varepsilon/3),
\]
such that for every $G\in\cG$ one can choose $r\in\{1,\ldots,s\}$ with
\begin{equation}\label{eq:finite-model}
 \widehat G_r=\sym\big((S^{n_r}N_\varepsilon)|_D\big),\qquad
 \norm{\widehat G_r-G}_\infty<\varepsilon.
\end{equation}
Every selected $\widehat G_r$ is strictly contractive, and
\begin{equation}\label{eq:family-law}
 \norm{u_{\widehat G_r}-u_G}_{\osc}
 \le\frac{2k\varepsilon}{1-q_*}.
\end{equation}
In particular, the local total-variation error is at most
\begin{equation}\label{eq:family-prediction}
 \tanh\left\{\frac{\varepsilon}{2}
       \left[m_\Lambda+\frac{kB_\Lambda}{1-q_*}\right]\right\},
\end{equation}
and the conditional-prediction error for observables in $[-1,1]$ is
at most twice this quantity.
\end{theorem}
\begin{proof}
The maps $G\mapsto\Delta(G)$ and $G\mapsto q_G$ are continuous by
\eqref{eq:diameter-cont}. They therefore attain their maxima on
the compact family, and monotonicity of $\tanh$ gives
$q_*=k\tanh(\Delta_*/4)$. For $k\ge2$, $q_*<1$ implies
$\Delta_*/4<\atanh(1/k)$, so the finite value of
$\varepsilon_*$ in~\eqref{eq:family-tolerance} is positive.
For $k=1$ every finite diameter gives a contraction constant below one,
which explains the infinite tolerance in that case.

Compactness of $\cG$ implies that it is covered by finitely many open
balls of radius $\varepsilon/3$ with centers in $\cG$. The set of
cardinalities of such finite covers is a nonempty subset of the positive
integers, so it has a least element. Choose centers
$G^1,\ldots,G^s\in\cG$ realizing this least cardinality; thus
$s=N(\cG,\varepsilon/3)$. By tail density, the addresses can be chosen
successively, with $n_r>n_{r-1}$ and
\[
 \norm{G_{n_r}^F-G^r}_\infty<\varepsilon/3,
 \qquad 1\le r\le s.
\]
The finite union
\[
 Q_* =\bigcup_{r=1}^s(D+n_rb)
\]
is compact. It is not necessary for its components to be disjoint,
because the target function $F$ is already defined continuously on
their union. Compact neural density supplies one finite network
$N_\varepsilon$ such that
$\norm{N_\varepsilon-F}_{C(Q_*)}<\varepsilon/3$.

For $z\in D$, $z+n_rb\in Q_*$. Moreover, swapping the two spin
arguments leaves $D=E\times E$ invariant. Thus both evaluations used
in symmetrization are controlled by the same approximation on $Q_*$,
and
\[
 \norm{\widehat G_r-G_{n_r}^F}_\infty
 \le\norm{N_\varepsilon-F}_{C(D+n_rb)}<\varepsilon/3.
\]
Given any $G\in\cG$, select a center with
$\norm{G-G^r}_\infty<\varepsilon/3$. Adding the network error,
the orbit error, and the net error gives
\[
 \norm{\widehat G_r-G}_\infty
 \le\norm{\widehat G_r-G_{n_r}^F}_\infty
    +\norm{G_{n_r}^F-G^r}_\infty
    +\norm{G^r-G}_\infty<\varepsilon,
\]
which is~\eqref{eq:finite-model}.

For every selected address, whether or not it is used for a particular
target, the first two error terms give
$\norm{\widehat G_r-G^r}_\infty<2\varepsilon/3<\varepsilon$.
Consequently
\[
 \Delta(\widehat G_r)
 \le\Delta(G^r)+4\norm{\widehat G_r-G^r}_\infty
 <\Delta_*+4\varepsilon.
\]
The choice $\varepsilon<\varepsilon_*$ ensures
$k\tanh(\Delta_*/4+\varepsilon)<1$, also for $k=1$ and every
finite $\varepsilon$. It follows that every selected readout has a
unique law. If $r$ is selected for a given $G$, apply
\cref{thm:stability} with zero residual and use
$q_G\le q_*$ and $\norm{\widehat G_r-G}_\infty<\varepsilon$:
\[
 \norm{u_{\widehat G_r}-u_G}_{\osc}
 \le\frac{2k\norm{\widehat G_r-G}_\infty}{1-q_G}
 \le\frac{2k\varepsilon}{1-q_*}.
\]
This proves~\eqref{eq:family-law}. Finally the log-weight oscillation
bound in \cref{thm:local} is at most
\[
 2m_\Lambda\varepsilon+
 B_\Lambda\frac{2k\varepsilon}{1-q_*}.
\]
Dividing by four inside $\tanh$ gives
\eqref{eq:family-prediction}; the expectation comparison for
$[-1,1]$-valued observables supplies its stated factor of two.
\end{proof}

\begin{proposition}\label[proposition]{prop:address-count}
Let $\cG\subset C_{\mathrm{sym}}(D)$ be nonempty and compact. If
$H_1,\ldots,H_s\in C_{\mathrm{sym}}(D)$ satisfy
$\min_r\norm{G-H_r}_\infty<\varepsilon$ for every $G\in\cG$, then
\begin{equation}\label{eq:address-lower}
 N(\cG,2\varepsilon)\le s.
\end{equation}
Thus the number of readouts in \cref{thm:finite-network} can be bounded
above and below by covering numbers at constant multiples of the
requested accuracy.
\end{proposition}
\begin{proof}
Let $I$ be the set of indices $r\in\{1,\ldots,s\}$ for which the
open $\varepsilon$-ball centered at $H_r$ meets $\cG$. Every index
outside $I$ can be discarded: by definition it approximates no member
of the target family with the required strict error. For each $r\in I$,
choose one $G^r\in\cG$ satisfying
$\norm{G^r-H_r}_\infty<\varepsilon$.
For any $G\in\cG$, the hypothesis supplies an index $r$ with
$\norm{G-H_r}_\infty<\varepsilon$. Such an index necessarily lies
in $I$. The triangle inequality then gives
\[
 \norm{G-G^r}_\infty
 \le\norm{G-H_r}_\infty+\norm{H_r-G^r}_\infty<2\varepsilon.
\]
Hence the open balls of radius $2\varepsilon$ centered at these
$G^r\in\cG$ cover $\cG$. There are at most $|I|\le s$ of them,
so the definition of the minimum covering number gives
\eqref{eq:address-lower}. Strict errors are used twice in the last
display; this is why the conclusion has the stated open-ball radius.
\end{proof}

\begin{remark}
The seed $F$ is universal before $\cG$ and $\varepsilon$ are chosen.
The finite network $N_\varepsilon$ depends on that family and accuracy,
but it is then shared by all tasks in the family. Its readout evaluates
the same network at shifted inputs; symmetrization uses two such
evaluations. Neither the theorem nor hypercyclicity bounds the largest
address or the network width. The covering number bounds only how many
addresses are used.
We use an unweighted translation so that a seed approximation error
is not amplified at readout: the error is simply bounded on the shifted
compact set $D+nb$. For comparison, if
$T_\lambda F(z)=\lambda F(z+b)$, then induction gives
$T_\lambda^nF(z)=\lambda^nF(z+nb)$. Applying the norm-one
symmetrization shows that replacing $F$ by $N$ changes the readout
at address $n$ by at most
$|\lambda|^n\norm{N-F}_{C(D+nb)}$. The unweighted choice removes
this address-dependent amplification factor.
\end{remark}

\begin{remark}
The finite-network existence conclusion at one prescribed accuracy
also has a proof without a universal seed. Choose a finite open
$\varepsilon/2$-net $G^1,\ldots,G^s$ in $\cG$. Because $D$ is
compact and $b\ne0$, its translates $D+nb$ escape every fixed compact
set as $n\to\infty$. Inductively choose distinct nonnegative integers
$n_r$ so that the finitely many compact sets $D+n_rb$ are pairwise
disjoint. Disjoint compact sets in this finite collection have positive
pairwise distance. Consequently each component is relatively open as
well as closed in their union, and the prescription
\[
 H(z)=G^r(z-n_rb),\qquad z\in D+n_rb,
\]
defines a continuous function on that compact union. It is bounded
there, and the Tietze extension theorem extends it continuously to
$\R^{2d}$. Compact neural density gives a single finite network $N$
with error less than $\varepsilon/2$ from $H$ on the union.

At address $n_r$, the target prescription is exactly $G^r$ on $D$.
Since $G^r$ is symmetric and symmetrization is norm-one, the readout
$\sym((S^{n_r}N)|_D)$ differs from $G^r$ by less than
$\varepsilon/2$. Every $G\in\cG$ is within $\varepsilon/2$ of
some $G^r$; adding the two strict errors gives readout error less
than $\varepsilon$. Under the tolerance
in~\eqref{eq:family-tolerance}, the same diameter comparison as in the
proof of \cref{thm:finite-network} proves contraction of the readouts,
and \cref{thm:stability,thm:local} give the same law and prediction
bounds. The orbit argument in \cref{thm:finite-network} instead
realizes finitely many prescribed readouts of a seed that was universal
before the family and accuracy were specified. Neither construction
supplies a network-width bound.
\end{remark}

\section{Continuation beyond global contraction}\label{sec:continuation}

The factor $q_G$ gives a global sufficient contraction test; its
failure does not identify or select a particular equilibrium. In a
coexistence regime, approximation must instead follow a specified
boundary-law branch. We therefore linearize the normalized equation at
one law and then combine local continuation with the compactness result
of \cref{thm:existence}. The latter is needed to exclude additional
solutions, rather than merely to continue the solutions already known.
Define the probability kernel
\begin{equation}\label{eq:tilted-transition}
 P_{G,u}(x,\dd y)=
 \frac{e^{G(x,y)+u(y)}}{a_{G,u}(x)}\nu(\dd y).
\end{equation}
At a boundary law, this is~\eqref{eq:transition}.

\begin{lemma}\label[lemma]{lem:derivatives}
The map $(G,u)\mapsto\Psi_G(u)$ from $C(E^2)\times X_0$ to $X_0$
is real analytic. Its first Fr\'echet derivatives are
\begin{align}
 (D_u\Psi_G(u)v)(x)
 &=k\left[\int_Ev(y)P_{G,u}(x,\dd y)
              -\int_Ev(y)P_{G,u}(x_0,\dd y)\right],\label{eq:derivative-u}\\
 (D_G\Psi_G(u)[H])(x)
 &=k\left[\int_EH(x,y)P_{G,u}(x,\dd y)
              -\int_EH(x_0,y)P_{G,u}(x_0,\dd y)\right].\label{eq:derivative-G}
\end{align}
The first derivative is compact on $X_0$, and
\begin{equation}\label{eq:derivative-norms}
 \norm{D_u\Psi_G(u)}_{\osc\to\osc}\le q_G,
 \qquad
 \norm{D_G\Psi_G(u)[H]}_{\osc}\le2k\norm{H}_\infty.
\end{equation}
\end{lemma}
\begin{proof}
We first justify differentiation in the function-space norms. Let
$J:X_0\to C(E^2)$ be the bounded linear map $(Ju)(x,y)=u(y)$;
indeed $\norm{Ju}_\infty=\norm u_\infty\le\norm u_{\osc}$.
In the Banach algebra $C(E^2)$, the exponential is represented by the
norm-convergent power series $\sum_{n\ge0}f^n/n!$ and is real analytic.
The map $\mathcal I:C(E^2)\to C(E)$ given by
$(\mathcal I f)(x)=\int f(x,y)\nu(\dd y)$ is bounded linear of norm
at most one. Thus $a_{G,u}=\mathcal I\exp(G+Ju)$ depends analytically
on $(G,u)$. Every such function has a strictly positive minimum:
\[
 a_{G,u}(x)\ge e^{-\norm G_\infty-\norm u_\infty}>0.
\]
For a fixed strictly positive $a\in C(E)$, the expansion
\[
 \log(a+w)=\log a+
 \sum_{n\ge1}\frac{(-1)^{n+1}}n(w/a)^n
\]
converges in $C(E)$ whenever $\norm{w/a}_\infty<1$. Hence logarithm
is real analytic on the open set of strictly positive functions.
Finally, $Qf=f-f(x_0)$ is bounded linear from $C(E)$ into $X_0$,
since $\norm{Qf}_{\osc}=\osc f\le2\norm f_\infty$.
The identity $\Psi_G(u)=kQ\log a_{G,u}$ proves the analyticity claim.

The derivative of $a_{G,u}$ in direction $(H,v)$ is
\[
 D a_{G,u}[H,v](x)=
 \int_E e^{G(x,y)+u(y)}\big(H(x,y)+v(y)\big)\nu(\dd y).
\]
Division by $a_{G,u}(x)$ is the derivative of logarithm. Applying
$kQ$ and taking separately $H=0$ and $v=0$ gives
\eqref{eq:derivative-u} and \eqref{eq:derivative-G}.

For compactness, fix $(G,u)$ and set
$p(x,y)=e^{G(x,y)+u(y)}/a_{G,u}(x)$. This is continuous on $E^2$.
For $\norm v_{\osc}\le1$ we have $\norm v_\infty\le1$, and therefore
\[
 \left|\int v(y)\big(p(x,y)-p(z,y)\big)\nu(\dd y)\right|
 \le\sup_y|p(x,y)-p(z,y)|.
\]
Uniform continuity of $p$ gives equicontinuity of these integrals in
$x$, while their absolute values are at most one because each
$p(x,\cdot)\nu$ is a probability measure. Arzel\`a--Ascoli proves
relative compactness of the integral-operator image of the unit ball.
Composing with the bounded anchoring operator $kQ$ preserves
compactness. The equivalence of the supremum and oscillation norms on
$X_0$ gives compactness in the stated norm.

For the first estimate in~\eqref{eq:derivative-norms}, apply
\eqref{eq:contraction} to $u+tv$ and $u$, divide by $|t|$, and let
$t\to0$. Fr\'echet differentiability gives
$\norm{D_u\Psi_G(u)v}_{\osc}\le q_G\norm v_{\osc}$.
For the second estimate put
$b_H(x)=\int H(x,y)P_{G,u}(x,\dd y)$. Since
$-\norm H_\infty\le b_H(x)\le\norm H_\infty$ for every $x$,
\[
 \norm{D_G\Psi_G(u)[H]}_{\osc}
 =k\osc b_H\le2k\norm H_\infty.
\]
These arguments also show explicitly that the derivative formulas take
values in $X_0$.
\end{proof}

\begin{definition}
A boundary law $u_*\in\cB(G_*)$ is nondegenerate if
\begin{equation}\label{eq:nondegenerate}
 I-D_u\Psi_{G_*}(u_*):X_0\longrightarrow X_0
 \quad\text{is boundedly invertible}.
\end{equation}
\end{definition}
To spell out the operator criterion, let $T=D_u\Psi_{G_*}(u_*)$.
The compactness of $T$ makes $I-T$ a Fredholm operator of index zero.
Consequently, if $Tv=v$ has only the solution $v=0$, then $I-T$ is
injective and its index-zero property makes it surjective. The bounded
inverse theorem then gives a bounded inverse. The converse is immediate.
Thus nondegeneracy is equivalent to the absence of a nonzero eigenvector
of $T$ with eigenvalue one. It permits eigenvalues of modulus greater
than one, and therefore does not require the ordinary fixed-point
iteration to be attracting.

\begin{theorem}\label{thm:continuation}
Let $u_*\in\cB(G_*)$ be nondegenerate. There are neighborhoods of
$G_*$ and $u_*$ in which the boundary-law equation has a unique branch
$G\mapsto u(G)$, real analytic, with
$u(G_*)=u_*$. Its first variation is
\begin{equation}\label{eq:response}
 Du(G_*)[H]
 =\big(I-D_u\Psi_{G_*}(u_*)\big)^{-1}
       D_G\Psi_{G_*}(u_*)[H].
\end{equation}
In particular, $\norm{u(G)-u_*}_{\osc}=O(\norm{G-G_*}_\infty)$.
For symmetric kernels, the associated finite-subtree marginals and
conditional predictions vary locally Lipschitz continuously.
If also $E\subset\R^d$ and $G_*$ is symmetric, every sufficiently
accurate symmetric orbit readout of $G_*$ has a boundary law on this
branch. Along any sequence of such readouts converging uniformly to
$G_*$, the corresponding branch laws converge uniformly to $u_*$.
\end{theorem}
\begin{proof}
Define $\mathcal F:C(E^2)\times X_0\to X_0$ by
$\mathcal F(G,u)=u-\Psi_Gu$. This map is real analytic by
\cref{lem:derivatives}, satisfies $\mathcal F(G_*,u_*)=0$, and has
partial derivative
\[
 D_u\mathcal F(G_*,u_*)=I-D_u\Psi_{G_*}(u_*).
\]
The last operator is a bounded isomorphism by nondegeneracy.
The analytic implicit-function theorem therefore supplies open
neighborhoods $V$ of $G_*$ and $W$ of $u_*$ and an analytic map
$u:V\to W$ such that
\[
 \{(G,v)\in V\times W:\mathcal F(G,v)=0\}
 =\{(G,u(G)):G\in V\}.
\]
This equality explains the asserted local uniqueness: other laws can
exist outside $W$, but every law in $W$ belongs to this branch.

Differentiate $u(G)-\Psi_G(u(G))=0$ at $G_*$ in direction $H$.
The chain rule gives
\[
 \big(I-D_u\Psi_{G_*}(u_*)\big)Du(G_*)[H]
 =D_G\Psi_{G_*}(u_*)[H].
\]
Applying the inverse yields~\eqref{eq:response}, including its sign.
Since $Du$ is continuous at $G_*$, a sufficiently small open ball
$V_0$ about $G_*$ has closure in $V$ and a bound
$\norm{Du(G)}\le C$ for all $G\in V_0$.
For $G_1,G_2\in V_0$, the segment between them remains in $V_0$;
integrating the derivative along this segment gives
\[
 \norm{u(G_1)-u(G_2)}_{\osc}
 \le C\norm{G_1-G_2}_\infty.
\]
In particular, take $G_2=G_*$ to obtain the stated $O$-estimate.

Restrict now to symmetric kernels. For a fixed connected subtree,
\cref{thm:local} applies with
$\delta=\norm{G_1-G_2}_\infty$ and
$D\le C\norm{G_1-G_2}_\infty$. The inequality $\tanh t\le t$
then gives a constant times $\norm{G_1-G_2}_\infty$ for its
total-variation and conditional-expectation bounds. Exact observations
are covered by \cref{prop:exact-conditioning} with the same argument.
Finally, if $E\subset\R^d$ and $G_*$ is symmetric,
\cref{lem:universal} provides readouts arbitrarily close to $G_*$.
Every sufficiently close readout belongs to $V_0$ and hence has the
branch law just constructed. For any sequence of such readouts
converging uniformly to $G_*$, the preceding Lipschitz estimate makes
the branch laws converge in oscillation norm and therefore uniformly.
\end{proof}

\begin{theorem}\label{thm:finite-count}
Assume every element of $\cB(G_*)$ is nondegenerate. Then this set is
finite, say $\cB(G_*)=\{u_1,\ldots,u_s\}$. For all $G$ in a
sufficiently small sup-norm neighborhood of $G_*$, $\cB(G)$ has
exactly $s$ elements. They are the real-analytic continuations of the
$u_i$, and all remain nondegenerate.
If the kernels are symmetric, they yield exactly $s$ distinct
homogeneous splitting Gibbs measures in the normalized continuous
boundary-law class.
\end{theorem}
\begin{proof}
At each $u\in\cB(G_*)$, local uniqueness in \cref{thm:continuation}
gives a neighborhood containing no other law for $G_*$. Thus every
point of $\cB(G_*)$ is isolated. The set is nonempty and compact by
\cref{thm:existence}. If it were infinite, choose a sequence of distinct
laws; compactness would give a convergent subsequence with limit in
the same set, contradicting isolation of that limit. Therefore
$\cB(G_*)=\{u_1,\ldots,u_s\}$ for a finite $s\ge1$.

Apply \cref{thm:continuation} at each pair $(G_*,u_i)$. Shrink the
resulting law neighborhoods to pairwise disjoint open sets $W_i$.
For $G$ in a common neighborhood $V_1$ of $G_*$, continuity of the
finitely many branches ensures $u_i(G)\in W_i$, and the graph
uniqueness assertion gives exactly one law in each $W_i$.
The union $W=\bigcup_{i=1}^sW_i$ is an open neighborhood of
$\cB(G_*)$. The final assertion of \cref{thm:existence} supplies
another neighborhood $V_2$ of $G_*$ such that
$\cB(G)\subset W$ for every $G\in V_2$. This is the step that rules
out extra solutions: if it failed, laws outside $W$ for a sequence
$G_j\to G_*$ would have a uniformly convergent subsequence with limit
in $\cB(G_*)\subset W$, an impossibility because $W$ is open.
For $G\in V_1\cap V_2$, the $s$ branch laws therefore exhaust
$\cB(G)$.

It remains to preserve nondegeneracy. Write
$L_i=I-D_u\Psi_{G_*}(u_i)$ and
$L_i(G)=I-D_u\Psi_G(u_i(G))$.
Analyticity of $\Psi$ and continuity of $u_i(G)$ imply
$\norm{L_i(G)-L_i}\to0$. After reducing the kernel neighborhood,
\[
 \norm{L_i^{-1}(L_i(G)-L_i)}<1
 \qquad(1\le i\le s).
\]
Since $L_i(G)=L_i\big[I+L_i^{-1}(L_i(G)-L_i)\big]$, a Neumann
series proves invertibility of every $L_i(G)$.
When the kernels are symmetric, \cref{prop:gibbs} associates a splitting
Gibbs measure to each law and proves injectivity on normalized laws.
The $s$ laws thus give exactly $s$ distinct measures in the stated class.
\end{proof}

\begin{corollary}\label[corollary]{cor:odd-count}
If every law in $\cB(G)$ is nondegenerate, then $\#\cB(G)$ is odd.
\end{corollary}
\begin{proof}
If $X_0=\{0\}$, the only law is zero and there is nothing to prove.
Assume otherwise and choose $R>R_G$. Let
$B=\{u\in X_0:\norm u_\infty<R\}$, an open bounded neighborhood
of zero also for the equivalent oscillation norm. For
$H(t,u)=u-t\Psi_Gu$, a zero with $0\le t\le1$ must satisfy
\[
 \norm u_\infty=t\norm{\Psi_Gu}_\infty\le R_G<R.
\]
Hence $H$ has no zero on $[0,1]\times\partial B$.
The map $(t,u)\mapsto t\Psi_Gu$ is jointly continuous and has relatively
compact image on $[0,1]\times\overline B$: multiply the compact
closure of $\Psi_G(\overline B)$ by scalars in the compact interval
$[0,1]$. It is therefore an admissible compact homotopy. Normalization
and homotopy invariance of Leray--Schauder degree give
\[
 \deg(I-\Psi_G,B,0)=\deg(I,B,0)=1
\]
\cite[Theorem~1.1]{LopezGomezSampedro2022}.

By \cref{thm:finite-count}, its zeros are $u_1,\ldots,u_s$.
Choose pairwise disjoint small balls $B_i$ about these zeros with
closures in $B$. To compute a local degree, write
\[
 (I-\Psi_G)(u_i+v)=L_iv+\varepsilon_i(v),\qquad
 L_i=I-D_u\Psi_G(u_i),\qquad
 \frac{\norm{\varepsilon_i(v)}_{\osc}}{\norm v_{\osc}}\longrightarrow0.
\]
Let $b_i=\norm{L_i^{-1}}^{-1}>0$ and reduce the radius so that
$\norm{\varepsilon_i(v)}_{\osc}\le b_i\norm v_{\osc}/2$.
For every $t\in[0,1]$ and every nonzero $v$ in this ball,
\[
 \norm{L_iv+t\varepsilon_i(v)}_{\osc}
 \ge b_i\norm v_{\osc}-\norm{\varepsilon_i(v)}_{\osc}
 \ge\tfrac12b_i\norm v_{\osc}>0.
\]
This supplies a zero-free local straight-line homotopy to $L_i$.
It is a compact perturbation of the identity, since $D_u\Psi_G(u_i)$
and the corresponding translated nonlinear map are compact on bounded
sets. The degree of the invertible linear compact perturbation $L_i$
is $+1$ or $-1$ \cite[formula~(1.2)]{LopezGomezSampedro2022}.
Additivity of degree therefore gives
$1=\sum_{i=1}^s\deg(I-\Psi_G,B_i,0)$, a sum of $s$ signs.
Reducing this equality modulo two yields $s\equiv1\pmod2$.
\end{proof}

\begin{remark}
The assumption concerns every law in the full solution set. If only
$s$ distinct nondegenerate
solutions are known, the argument gives at least $s$ nearby solutions.
Oddness alone cannot certify completeness of a numerical search:
additional zeros may have cancelling local degrees.
At a degenerate law, a branch can split or disappear, and uniform
kernel approximation alone does not preserve a critical parameter.
\end{remark}

\begin{proposition}\label[proposition]{prop:local-validation}
Let $G_0,G\in C(E^2)$ and $u_0\in X_0$. Suppose
\[
 R_0=(I-D_u\Psi_{G_0}(u_0))^{-1}
\]
exists, and let $M_0\ge\norm{R_0}_{\osc\to\osc}$,
$\delta_0=\norm{G-G_0}_\infty$, and
$\eta_0\ge\norm{u_0-\Psi_Gu_0}_{\osc}$. For $r>0$ put
\begin{equation}\label{eq:validation-constant}
 c_r=2kM_0\tanh\left(\frac{2\delta_0+r}{4}\right).
\end{equation}
If
\begin{equation}\label{eq:validation-conditions}
 c_r<1,\qquad M_0\eta_0\le(1-c_r)r,
\end{equation}
then $G$ has exactly one logarithmic boundary law $u$ in
$\{v\in X_0:\norm{v-u_0}_{\osc}\le r\}$, and
\begin{equation}\label{eq:validation-error}
 \norm{u-u_0}_{\osc}\le\frac{M_0\eta_0}{1-c_r}.
\end{equation}
No global contraction assumption on either kernel is required, and
$u_0$ need not be a boundary law of $G_0$.
\end{proposition}
\begin{proof}
We first bound how the derivative changes with the kernel and candidate.
Fix $u\in X_0$ and put $d_0=\norm{u-u_0}_{\osc}$. For each $x$,
the ratio of the unnormalized tilted weights in
$P_{G,u}(x,\cdot)$ and $P_{G_0,u_0}(x,\cdot)$ has logarithm
\[
 G(x,y)-G_0(x,y)+u(y)-u_0(y).
\]
Its oscillation in $y$ is at most $2\delta_0+d_0$. Normalizing the
weights subtracts a constant from this logarithm and does not affect
oscillation. Applying \cref{lem:TV} separately at each $x$ gives
\[
 \sup_x\norm{P_{G,u}(x,\cdot)-P_{G_0,u_0}(x,\cdot)}_{\TV}
 \le\tanh\left(\frac{2\delta_0+d_0}{4}\right)=:\vartheta.
\]
For probability measures $p,q$ and a bounded real $v$,
$|\int v\dd(p-q)|\le\osc(v)\norm{p-q}_{\TV}$. If $\osc(v)=0$,
both sides vanish. Otherwise the constant part of $v$ integrates to zero,
and after rescaling its range
to $[0,1]$ the inequality follows from the layer-cake representation
$\int f\dd(p-q)=\int_0^1[p(f>t)-q(f>t)]\dd t$.
Consequently the function
\[
 b_v(x)=\int_Ev(y)
       \big[P_{G,u}(x,\dd y)-P_{G_0,u_0}(x,\dd y)\big]
\]
satisfies $|b_v(x)|\le\vartheta\norm v_{\osc}$ for every $x$.
The derivative difference in~\eqref{eq:derivative-u} is
$k[b_v(x)-b_v(x_0)]$. Its oscillation is $k\osc b_v$, giving
\begin{equation}\label{eq:derivative-comparison}
 \norm{D_u\Psi_G(u)-D_u\Psi_{G_0}(u_0)}_{\osc\to\osc}
 \le2k\tanh\left(\frac{2\delta_0+d_0}{4}\right).
\end{equation}

Let $\overline B_r=\{u:\norm{u-u_0}_{\osc}\le r\}$ and define
$T(u)=u-R_0(u-\Psi_Gu)$. The identity
$R_0(I-D_u\Psi_{G_0}(u_0))=I$ yields
\[
 DT(u)=R_0\big[D_u\Psi_G(u)-D_u\Psi_{G_0}(u_0)\big].
\]
For $u\in\overline B_r$, \eqref{eq:derivative-comparison} gives
$\norm{DT(u)}\le c_r$. The ball is convex, so integrating the
derivative along the line segment from $u$ to $v$ proves
$\norm{T(u)-T(v)}_{\osc}\le c_r\norm{u-v}_{\osc}$ on that ball.
At its center,
\[
 \norm{T(u_0)-u_0}_{\osc}
 =\norm{R_0(u_0-\Psi_Gu_0)}_{\osc}\le M_0\eta_0.
\]
Thus for every $u\in\overline B_r$,
\[
 \norm{T(u)-u_0}_{\osc}
 \le c_r\norm{u-u_0}_{\osc}+M_0\eta_0
 \le c_rr+(1-c_r)r=r.
\]
The ball is a closed subset of the Banach space $X_0$, hence complete.
The assumptions make $T$ a strict contraction from this ball to itself,
so Banach's theorem gives a unique fixed point there. Since $R_0$ is
injective, $T(u)=u$ is equivalent to $u-\Psi_Gu=0$; the fixed point
is precisely the claimed law. Finally,
\[
 \norm{u-u_0}_{\osc}
 \le\norm{T(u)-T(u_0)}_{\osc}+\norm{T(u_0)-u_0}_{\osc}
 \le c_r\norm{u-u_0}_{\osc}+M_0\eta_0.
\]
Rearranging, using $1-c_r>0$, proves~\eqref{eq:validation-error}.
\end{proof}

\begin{remark}
If $u_0\in\cB(G_0)$, \cref{lem:perturb-map} allows
$\eta_0=2k\delta_0$. The proposition also validates approximations
to branches that repel ordinary fixed-point iteration. For numerical
use, both the residual bound and the inverse-norm bound $M_0$ must
be certified. Applying it to several disjoint balls proves the
existence of those branches; excluding additional laws outside the
balls is a separate step. The compactness argument in
\cref{thm:finite-count} gives such an exclusion for sufficiently small
perturbations, without specifying a numerical perturbation radius.
\end{remark}

\section{Certified quadrature and evaluation errors}\label{sec:numerics}

The residual in \cref{thm:stability} is an oscillation over the whole
spin space, not only over a numerical grid. A small list of nodal
residuals leaves two questions: how much did quadrature change the
integral recursion, and how much can the residual vary between grid
points? The estimates below answer these separately using positive
quadrature and certified continuity moduli, without requiring derivatives.
They also provide residual input for
\cref{prop:local-validation}; that proposition additionally requires
an inverse-norm bound.

Let $\nu_m=\sum_{j=1}^mw_j\delta_{y_j}$ be a probability quadrature
measure with $w_j>0$, and define $a^{(m)}_{G,u}$ and $\Psi^{(m)}_G$
by replacing $\nu$ with $\nu_m$. For a candidate
$\widetilde u\in X_0$ and approximate log-kernel $\widetilde G$, suppose
\begin{equation}\label{eq:quad-bound}
 \sup_{x\in E}\left|
 a^{(m)}_{\widetilde G,\widetilde u}(x)
       -a_{\widetilde G,\widetilde u}(x)\right|\le e_m.
\end{equation}
Write $C=\norm{\widetilde G}_\infty+\norm{\widetilde u}_\infty$.
Both integrals in~\eqref{eq:quad-bound} are at least $e^{-C}$, so
\begin{equation}\label{eq:log-quad}
 \sup_x\left|\log a^{(m)}_{\widetilde G,\widetilde u}(x)
          -\log a_{\widetilde G,\widetilde u}(x)\right|
 \le\log(1+e^Ce_m).
\end{equation}
Indeed, the larger of the two integrals is at most the smaller plus
$e_m$, and their ratio is at most $1+e^Ce_m$.

Let $X_\eta\subset E$ be a finite $\eta$-net, meaning that every point
of $E$ is at distance at most $\eta$ from a point of $X_\eta$. Define
\begin{align*}
 r_m(x)&=\widetilde u(x)-\Psi^{(m)}_{\widetilde G}\widetilde u(x),\\
 \rho_{m,\eta}&=\max_{x\in X_\eta}r_m(x)-\min_{x\in X_\eta}r_m(x),\\
 \omega_{\widetilde u}(\eta)&=
 \sup_{d(x,z)\le\eta}|\widetilde u(x)-\widetilde u(z)|,\\
 \omega^x_{\widetilde G}(\eta)&=
 \sup_{\substack{d(x,z)\le\eta\\y\in E}}
             |\widetilde G(x,y)-\widetilde G(z,y)|.
\end{align*}

\begin{proposition}\label[proposition]{prop:quad-certificate}
Under~\eqref{eq:quad-bound},
\begin{equation}\label{eq:rho-certified}
 \norm{\widetilde u-\Psi_{\widetilde G}\widetilde u}_{\osc}
 \le\rho_{m,\eta}
       +2\omega_{\widetilde u}(\eta)
       +2k\omega^x_{\widetilde G}(\eta)
       +2k\log(1+e^Ce_m).
\end{equation}
Consequently, the right side is an admissible $\rho$ in
\cref{thm:stability,cor:budget}, and can be used as $\eta_0$ in
\cref{prop:local-validation} for the corresponding target kernel
and candidate. To obtain a numerical certificate, the quadrature
error, continuity moduli, and any residual-evaluation error must
themselves have certified upper bounds.
\end{proposition}
\begin{proof}
First, probability quadrature preserves the logarithmic row-comparison
argument. For $x,z\in E$ and
$b=\sup_y|\widetilde G(x,y)-\widetilde G(z,y)|$, every quadrature
summand at $x$ is between $e^{-b}$ and $e^b$ times its counterpart at
$z$. Positivity of all weights gives
\[
 |\Psi^{(m)}_{\widetilde G}\widetilde u(x)
       -\Psi^{(m)}_{\widetilde G}\widetilde u(z)|\le kb.
\]
Therefore, when $d(x,z)\le\eta$,
\[
 |r_m(x)-r_m(z)|
 \le\omega_{\widetilde u}(\eta)
        +k\omega^x_{\widetilde G}(\eta)=:\chi_\eta.
\]
The continuous function $r_m$ attains a maximum at $x_+$ and a minimum
at $x_-$ because $E$ is compact. Choose grid points $z_+,z_-\in X_\eta$
within distance $\eta$ of these two points. Then
\begin{align*}
 \osc_Er_m
 &=r_m(x_+)-r_m(x_-)\\
 &\le r_m(z_+)-r_m(z_-)+2\chi_\eta\\
 &\le\rho_{m,\eta}
       +2\omega_{\widetilde u}(\eta)
       +2k\omega^x_{\widetilde G}(\eta).
\end{align*}
No assumption that the grid contains $x_0$ is used.

To control the remaining quadrature error, set
\[
 J_m(x)=\log a^{(m)}_{\widetilde G,\widetilde u}(x)
                       -\log a_{\widetilde G,\widetilde u}(x),
 \qquad \epsilon_m=\log(1+e^Ce_m).
\]
Equation~\eqref{eq:log-quad} says $\norm{J_m}_\infty\le\epsilon_m$.
The definition of the normalized recursion gives
\[
 \Psi^{(m)}_{\widetilde G}\widetilde u
      -\Psi_{\widetilde G}\widetilde u
 =k[J_m-J_m(x_0)],
\]
whose oscillation is at most $2k\epsilon_m$.
The exact residual is the sum of $r_m$ and this map difference.
Subadditivity of oscillation now yields~\eqref{eq:rho-certified}.
The last assertions follow because the stability theorems require an
upper bound on that exact residual, not a particular method of computing
it. Certified upper bounds on each displayed input can therefore be
substituted monotonically in the right-hand side.
\end{proof}

For example, if
$y\mapsto e^{\widetilde G(x,y)+\widetilde u(y)}$ is uniformly
$L_m$-Lipschitz, one may take
\begin{equation}\label{eq:W1}
 e_m=L_m W_1(\nu_m,\nu).
\end{equation}
To verify this assertion, write
$f_x(y)=e^{\widetilde G(x,y)+\widetilde u(y)}$ and let $\gamma$ be
any coupling with first marginal $\nu_m$ and second marginal $\nu$.
For every $x$,
\[
 \left|\int f_x\dd\nu_m-\int f_x\dd\nu\right|
 =\left|\int_{E^2}[f_x(y)-f_x(z)]\gamma(\dd y,\dd z)\right|
 \le L_m\int_{E^2}d(y,z)\gamma(\dd y,\dd z).
\]
The bound is uniform in $x$. Taking the infimum over couplings gives
\eqref{eq:W1}; all transport costs are finite because $E$ is compact.
The inequality $\log(1+t)\le t$ shows that the preceding certificate
is at least as sharp as using $2ke^Ce_m$ for its last term.

For evaluation errors, suppose the values actually reported at the grid
are $\widehat r_m(z)$ with
$|\widehat r_m(z)-r_m(z)|\le\zeta$ for every $z\in X_\eta$.
Taking a maximum and a minimum separately gives
\[
 \rho_{m,\eta}\le
 \max_{X_\eta}\widehat r_m-\min_{X_\eta}\widehat r_m+2\zeta.
\]
Thus the certificate computed from the reported range has the additional
term $2\zeta$. Errors already included in this uniform residual-evaluation
bound should not be added a second time.

\begin{proposition}\label[proposition]{prop:partition-quad}
Suppose $C_1,\ldots,C_m$ is a finite Borel partition of $E$ up to a
$\nu$-null set, $w_j=\nu(C_j)>0$, and representatives $y_j\in C_j$
satisfy $d(y,y_j)\le h$ for $\nu$-almost every $y\in C_j$.
Define
\[
 \omega^y_{\widetilde G}(h)=
 \sup_{\substack{d(y,z)\le h\\x\in E}}
 |\widetilde G(x,y)-\widetilde G(x,z)|,
 \qquad \xi_h=\omega^y_{\widetilde G}(h)+\omega_{\widetilde u}(h).
\]
Then
\begin{equation}\label{eq:partition-log-error}
 \sup_x|\log a^{(m)}_{\widetilde G,\widetilde u}(x)
                 -\log a_{\widetilde G,\widetilde u}(x)|\le\xi_h.
\end{equation}
Consequently, the term $2k\log(1+e^Ce_m)$ in
\eqref{eq:rho-certified} may be replaced by $2k\xi_h$, without any
dependence on the absolute size of the integrand.
\end{proposition}
\begin{proof}
For $\nu$-almost every $y\in C_j$, the cell-radius assumption and the
definitions of the two moduli give
\[
 |\widetilde G(x,y)+\widetilde u(y)
           -\widetilde G(x,y_j)-\widetilde u(y_j)|\le\xi_h
 \qquad\text{for every }x\in E.
\]
The exceptional set here can be chosen independently of $x$, since
only the geometric inequality $d(y,y_j)\le h$ is needed.
Exponentiation yields
\[
 e^{-\xi_h}e^{\widetilde G(x,y_j)+\widetilde u(y_j)}
 \le e^{\widetilde G(x,y)+\widetilde u(y)}
 \le e^{\xi_h}e^{\widetilde G(x,y_j)+\widetilde u(y_j)}.
\]
Integrate on $C_j$ and use $w_j=\nu(C_j)$ exactly. Summing over the
partition, whose complement is null, gives
\[
 e^{-\xi_h}a^{(m)}_{\widetilde G,\widetilde u}(x)
 \le a_{\widetilde G,\widetilde u}(x)
 \le e^{\xi_h}a^{(m)}_{\widetilde G,\widetilde u}(x).
\]
Both sides are positive, so their logarithmic ratio has absolute value
at most $\xi_h$. This proves~\eqref{eq:partition-log-error} uniformly
in $x$. In the proof of \cref{prop:quad-certificate}, the only use
of the absolute quadrature estimate was to bound $\norm{J_m}_\infty$.
Replacing that bound by $\xi_h$ gives the claimed contribution
$2k\xi_h$ and leaves the grid-modulus terms unchanged. Null cells
contribute zero to the exact integral and may be omitted. Approximate
cell masses do not satisfy the exact integration step above; their
additional discrepancy must be bounded separately.
\end{proof}

\begin{proposition}\label[proposition]{prop:quad-consistency}
Suppose $\nu_m$ converges weakly to $\nu$ and $G_m\to G$ uniformly.
If $u_m=\Psi^{(m)}_{G_m}u_m$, every subsequence has a further
subsequence converging uniformly to an element of $\cB(G)$.
If $q_G<1$, then $u_m\to u_G$ uniformly. In this case the quadrature
maps are themselves strictly contractive for all sufficiently large
$m$.
\end{proposition}
\begin{proof}
The row-comparison estimates of \cref{lem:compact-map} use only that
the reference measure is a probability measure. Hence the fixed-point
identity gives
\[
 \norm{u_m}_\infty\le
 k\sup_{x,y}|G_m(x,y)-G_m(x_0,y)|,
 \qquad
 |u_m(x)-u_m(z)|\le k\sup_y|G_m(x,y)-G_m(z,y)|.
\]
Uniform convergence $G_m\to G$ bounds the first expression uniformly
in $m$ and makes the family $(G_m)$ equicontinuous on $E^2$.
For the latter point, control a sufficiently long tail using
$|G_m(x,y)-G_m(z,y)|\le2\norm{G_m-G}_\infty+
|G(x,y)-G(z,y)|$, and choose a common modulus for the remaining
finite set of kernels. It follows that $(u_m)$ is uniformly bounded
and equicontinuous. Every subsequence therefore has a further uniformly
convergent subsequence by Arzel\`a--Ascoli. Relabel it so that $u_m\to u$.
Since every $u_m(x_0)=0$, the limit belongs to $X_0$.

Set $f_m(x,y)=e^{G_m(x,y)+u_m(y)}$ and
$f(x,y)=e^{G(x,y)+u(y)}$. The exponents converge uniformly and remain
in a bounded interval, on which the exponential is Lipschitz; hence
$\norm{f_m-f}_{C(E^2)}\to0$. We claim
\[
 \sup_x\left|\int f_m(x,y)\nu_m(\dd y)
                  -\int f(x,y)\nu(\dd y)\right|\longrightarrow0.
\]
The portion obtained by replacing $f_m$ with $f$ is at most
$\norm{f_m-f}_\infty$. For the remaining portion, the map
$x\mapsto f(x,\cdot)$ is continuous from compact $E$ into $C(E)$,
so its image is compact. Fix $\epsilon>0$ and choose a finite
$\epsilon$-net $g_1,\ldots,g_N$ of this image in the supremum norm.
For each $x$, take a center $g_\ell$ within $\epsilon$. Since both
measures have mass one,
\[
 \left|\int f(x,y)(\nu_m-\nu)(\dd y)\right|
 \le2\epsilon+
 \max_{1\le\ell\le N}\left|\int g_\ell\dd\nu_m-\int g_\ell\dd\nu\right|.
\]
Weak convergence makes the finite maximum tend to zero. Taking the
supremum over $x$ and then letting $\epsilon\downarrow0$ proves the
claim. The integrals also have a common positive lower bound because
$G_m$ and $u_m$ are uniformly bounded. Their logarithms thus converge
uniformly. Passing to the limit in
$u_m=k[\log a^{(m)}_{G_m,u_m}-\log a^{(m)}_{G_m,u_m}(x_0)]$
gives $u=\Psi_Gu$.

If $q_G<1$, \cref{thm:stability} identifies every such subsequential
limit with $u_G$. If the full sequence did not converge uniformly to
$u_G$, some subsequence would stay at distance at least a fixed
$\epsilon>0$ from $u_G$, but its convergent further subsequence would
have limit $u_G$, a contradiction.
For clarity, the final contraction argument does not require the discrete
measure to have full support. Define nodal evaluation
$\mathcal R_m:C(E)\to\R^m$ and $B_m:\R^m\to C(E)$ by
\[
 \mathcal R_m h=(h(y_1),\ldots,h(y_m)),\qquad
 (B_m c)(x)=\sum_{j=1}^m w_j e^{G_m(x,y_j)}c_j.
\]
Every nonzero nonnegative vector is sent by $B_m$ to a strictly positive
continuous function because every $w_j>0$. The two-sum cross-ratio
calculation used in \cref{lem:birkhoff} bounds its projective diameter
by $\Delta(G_m)$. Birkhoff's theorem therefore bounds its contraction
coefficient by $\tanh(\Delta(G_m)/4)$. For positive $h,g$,
$d_H(\mathcal R_mh,\mathcal R_mg)\le d_H(h,g)$, since taking extrema
over the nodes cannot increase oscillation. The quadrature operator
factors as $B_m\mathcal R_m$; anchoring and taking the $k$th power give
\[
 \norm{\Psi^{(m)}_{G_m}v-\Psi^{(m)}_{G_m}w}_{\osc}
 \le k\tanh(\Delta(G_m)/4)\norm{v-w}_{\osc}.
\]
Continuity of $\Delta$ makes the coefficient tend to $q_G<1$.
For all sufficiently large $m$ the quadrature maps are strict
contractions on the complete space $X_0$, as asserted; full support
of the discrete quadrature measure is not required for this estimate.
\end{proof}

\section{Empirical interactions and robust coexistence}\label{sec:applications}

\subsection{A symmetric latent-variable model}
Let
\[
 E=[0,1]\times\{-1,+1\},\qquad
 \nu(\dd t,\dd\sigma)=\dd t\,
                 \tfrac12(\delta_{-1}+\delta_{+1})(\dd\sigma),
 \qquad x_0=(0,-1).
\]
For a continuous symmetric interaction $L$ on $[0,1]^2$ and
$\beta>0$, set
\begin{equation}\label{eq:spin-kernel}
 G_L((t,\sigma),(s,\tau))=\beta\sigma\tau L(t,s).
\end{equation}
The edge Hamiltonian is $-L(t,s)\sigma\tau$.
Thus $e^{\beta L}$ weights aligned spins and $e^{-\beta L}$ weights
opposite spins. This convention is important: $e^{-\beta L}$ alone
is not the transfer kernel of this model.

Writing $h(t,+1)=f(t)$ and $h(t,-1)=g(t)$, direct summation over
the two possible neighboring spins gives
\begin{align*}
 (A_{G_L}h)(t,+1)
 &=\tfrac12\int_0^1
       [e^{\beta L(t,s)}f(s)+e^{-\beta L(t,s)}g(s)]\dd s,\\
 (A_{G_L}h)(t,-1)
 &=\tfrac12\int_0^1
       [e^{-\beta L(t,s)}f(s)+e^{\beta L(t,s)}g(s)]\dd s.
\end{align*}
The normalization point is the state $(0,-1)$, so the denominator of
both component equations is $(A_{G_L}h)(0,-1)$. Substitution into
\eqref{eq:boundary-law} therefore gives
\begin{align}
 f(t)&=\left[
 \frac{\int_0^1[e^{\beta L(t,s)}f(s)+e^{-\beta L(t,s)}g(s)]\dd s}
      {\int_0^1[e^{-\beta L(0,s)}f(s)+e^{\beta L(0,s)}g(s)]\dd s}
             \right]^k,\label{eq:two-component-f}\\
 g(t)&=\left[
 \frac{\int_0^1[e^{-\beta L(t,s)}f(s)+e^{\beta L(t,s)}g(s)]\dd s}
      {\int_0^1[e^{-\beta L(0,s)}f(s)+e^{\beta L(0,s)}g(s)]\dd s}
             \right]^k.\label{eq:two-component-g}
\end{align}
The factor $1/2$ in $\nu$ cancels. These compatibility equations are
derived here for the symmetric interaction~\eqref{eq:spin-kernel}.
The empirical-loss interpretation described in the Introduction is
used below as a modeling choice; symmetrization specifies the
unordered-edge interaction to which our theorems apply.

The cross-ratio quantity can be computed exactly in this
spin-augmented model:
\[
 \Delta(G_L)=4\beta\norm{L}_\infty.
\]
The upper bound follows from~\eqref{eq:diameter-cont}, since
$\norm{G_L}_\infty=\beta\norm L_\infty$. For the reverse inequality,
choose $(t_*,s_*)$ with $|L(t_*,s_*)|=\norm L_\infty$; such a pair
exists by compactness. If this maximum is positive, write
$\epsilon_*\in\{-1,+1\}$ for the sign of $L(t_*,s_*)$, and take
\[
 x=(t_*,+1),\quad z=(t_*,-1),\quad
 y=(s_*,\epsilon_*),\quad w=(s_*,-\epsilon_*).
\]
Then $G_L(x,y)=G_L(z,w)=\beta\norm L_\infty$, while
$G_L(x,w)=G_L(z,y)=-\beta\norm L_\infty$. The associated cross-ratio
sum is $4\beta\norm L_\infty$, which attains the upper bound. If
$\norm L_\infty=0$, both sides vanish and the identity is immediate.
In particular, if $\norm{L}_\infty\le M$, then
\begin{equation}\label{eq:loss-criterion}
 q_{G_L}\le k\tanh(\beta M).
\end{equation}
For any two interactions,
\[
 \norm{G_{\widetilde L}-G_L}_\infty
 =\beta\norm{\widetilde L-L}_\infty,
\]
because the additional factor $\sigma\tau$ has absolute value one.
Consequently an interaction error at most $\varepsilon$ is a
log-kernel error at most $\beta\varepsilon$. With an exact boundary
law for the approximating kernel, the residual term in
\cref{thm:stability} is zero; using
$1-q_{G_L}\ge1-k\tanh(\beta M)>0$ gives
\begin{equation}\label{eq:loss-bound}
 \norm{u_{G_{\widetilde L}}-u_{G_L}}_{\osc}
 \le\frac{2k\beta\varepsilon}{1-k\tanh(\beta M)}
\end{equation}
whenever $k\tanh(\beta M)<1$; existence for the approximate kernel
is sufficient to apply the estimate.

\begin{remark}\label{rem:latent-conditioning}
In this product spin space, one may prescribe latent coordinates
$t_v=z_v$ at any finite set $O\subset\Lambda$, while retaining all
unobserved coordinates, including the spins at vertices in $O$, as free
variables. Inserting $z$ into the positive continuous subtree weight
and normalizing with respect to Lebesgue measure on the remaining
latent coordinates and the counting probability measure on the free
spins gives a canonical conditional density at every $z$.
Fubini's theorem and uniform continuity justify this version exactly
as in \cref{prop:exact-conditioning}. Freezing coordinates cannot
increase the global log-weight oscillation. Thus
\eqref{eq:local-TV} and its twice-as-large expectation bound hold
uniformly in the prescribed latent values. Prescribed spin observations
may be included by restricting the free spin configurations before
normalization. The sharper coefficients $e_U,B_U$ in
\eqref{eq:exact-conditional-TV} apply when full vertex states are
observed; latent-only observations leave the corresponding spins free.
\end{remark}

An orbit implementation can encode $L$ directly on $\R^2$, instead
of encoding $G_L$ on $\R^4$. Symmetrize the loss readout and then use
\eqref{eq:spin-kernel}. For nonnegative losses, the additional map
$r\mapsto\max\{0,r\}$ preserves nonnegativity and does not increase
the sup-norm error relative to a nonnegative target. Indeed, for a
target value $a\ge0$ the error is unchanged when $r\ge0$, whereas
for $r<0$ the clipped error is $a\le a-r=|r-a|$. Applying this
pointwise proves the sup-norm assertion. All the
finite-network and residual estimates then apply with the
log-kernel error $\delta=\beta\varepsilon$.

\subsection{Relation to the empirical-loss construction of \cite{Abdullaev2026}}\label{sec:abdullaev-relation}

Abdullaev et al.~\cite{Abdullaev2026} use a latent parameter and a
binary spin at each vertex, with Hamiltonian (3), empirical kernel (13),
and compatibility recursion (7). Their Theorem~1 treats $k=1$ under
positive loss, Section~5 uses conditional spin means, and Section~4.2.4
includes $L(t,s)=t+s$. We now identify this recursion in our notation
and derive quantitative consequences for it.

Here is the identification in our notation. Write a vertex state as
$x=(t,\sigma)\in[0,1]\times\{-1,+1\}$ and put
\begin{equation}\label{eq:abdullaev-block-kernel}
 K_{G_L}((t,\sigma),(s,\tau))
 =e^{\beta\sigma\tau L(t,s)}
 =\begin{cases}
    \eta(t,s),&\sigma=\tau,\\
    \eta(t,s)^{-1},&\sigma\ne\tau,
   \end{cases}
 \qquad \eta(t,s)=e^{\beta L(t,s)}.
\end{equation}
For a positive field $h(t,+1)=f(t)$, $h(t,-1)=g(t)$, direct integration
against our reference probability measure gives
\begin{align}
 (A_{G_L}h)(t,+1)
 &=\frac12\int_0^1[\eta(t,s)f(s)+\eta(t,s)^{-1}g(s)]\dd s,
 \label{eq:abdullaev-block-plus}\\
 (A_{G_L}h)(t,-1)
 &=\frac12\int_0^1[\eta(t,s)^{-1}f(s)+\eta(t,s)g(s)]\dd s.
 \label{eq:abdullaev-block-minus}
\end{align}
Normalizing at $x_0=(0,-1)$ divides both expressions by the second
one evaluated at $t=0$. Raising these ratios to the $k$th power gives
exactly~\eqref{eq:two-component-f}--\eqref{eq:two-component-g}.
Conversely, set $f(t,v)=f(t)$ and $g(t,v)=g(t)$ in
\cite[equation~(7)]{Abdullaev2026}. Each of the $k$ successor factors
is then identical. When $\xi=L$ is continuous and symmetric, that
homogeneous positive compatibility problem is exactly
\eqref{eq:two-component-f}--\eqref{eq:two-component-g}.
The factor $1/2$ cancels from each ratio, so using a probability
measure on the two spins instead of unnormalized counting measure
does not change the recursion or the normalized finite-volume laws.
The boundary-law variable is a positive weight: an additive boundary
field $a(t,\sigma)$ is represented by
$h(t,\sigma)=\exp\{a(t,\sigma)-a(0,-1)\}$.
This separates our positive $h$ from an additive boundary-field
notation. Homogeneity makes all $k$ incoming subtree weights equal;
the full degree $k+1$ enters the stationary root density in
\eqref{eq:stationary}, not the exponent in the cavity equation.

Exact identification of the undirected Gibbs models requires a symmetric
interaction. If a raw empirical pair loss $L_N^{\mathrm{raw}}$ is
asymmetric, our choice is
\[
 L_N(t,s)=\tfrac12[L_N^{\mathrm{raw}}(t,s)
                         +L_N^{\mathrm{raw}}(s,t)].
\]
This agrees with the raw loss when it is symmetric; otherwise it defines
a different, explicitly symmetric interaction. The operator estimates
remain meaningful without symmetry, but the reversible undirected Gibbs
construction in \cref{prop:gibbs} uses it. The sign in
\eqref{eq:abdullaev-block-kernel} also matters. A scalar kernel
$e^{-\beta L}$ alone omits the aligned-spin block and is not the transfer
operator of the spin-augmented Hamiltonian~\eqref{eq:spin-kernel}.
Interpreting a loss as a coupling strength is therefore a modeling
choice, distinct from simply assigning a scalar Boltzmann penalty to
that loss.

Our quantitative contribution can now be stated for precisely this
recursion. If $\norm{\widetilde L-L}_\infty\le\varepsilon$ and a
candidate logarithmic field $\widetilde u$ has residual at most $\rho$
for $G_{\widetilde L}$, then \cref{thm:stability} gives
\begin{equation}\label{eq:abdullaev-law-budget}
 \norm{\widetilde u-u_{G_L}}_{\osc}
 \le\frac{\rho+2k\beta\varepsilon}
 {1-k\tanh(\beta\norm{L}_\infty)}
 \quad\text{if }k\tanh(\beta\norm{L}_\infty)<1.
\end{equation}
For a target vertex $v$ and finitely many observed spins, choose a finite
connected subtree containing those vertices. The observable
$\sigma_v\in\{-1,+1\}$ is bounded by one, so
\cref{thm:local,cor:budget} converts~\eqref{eq:abdullaev-law-budget}
into an explicit bound on the change of its conditional mean. Thus the
estimate concerns the stability of the Gibbs predictor under errors
in the empirical interaction and its boundary-law solve.
\Cref{prop:quad-certificate,prop:partition-quad,cor:sample-budget}
specify how quadrature, evaluation, and sampling errors enter this
comparison. For $k=1$, compactness makes $q_{G_L}<1$ for every continuous
real-valued $L$, so the operator uniqueness statement does not require
$L>0$. The Gibbs interpretation additionally assumes symmetry, as above.

For a concrete baseline, specialize the general criterion to $k=2$ and
$L_0(t,s)=t+s$. Since $\norm{L_0}_\infty=2$, the exact diameter
calculation following~\eqref{eq:two-component-g} gives
\[
 q_{G_{L_0}}=2\tanh(2\beta)<1
 \quad\Longleftrightarrow\quad
 0<\beta<\tfrac14\log3.
\]
Consequently there is exactly one normalized homogeneous boundary law
in this explicit high-temperature range. If
$\norm{\widetilde L-L_0}_\infty\le\varepsilon$, every candidate with
residual $\rho$ satisfies
\[
 \norm{\widetilde u-u_{G_{L_0}}}_{\osc}
 \le\frac{\rho+4\beta\varepsilon}{1-2\tanh(2\beta)}.
\]
For a connected subtree $\Lambda$, its conditional-prediction error is
therefore at most
\[
 2\tanh\left\{\frac14\left[
 2m_\Lambda\beta\varepsilon+
 B_\Lambda\frac{\rho+4\beta\varepsilon}{1-2\tanh(2\beta)}
 \right]\right\}.
\]
These statements follow directly from our operator and likelihood-ratio
estimates and use no global phase-counting assertion for $L_0$.
Our coexistence application instead starts from the constant interaction
$L\equiv J$, proves its complete boundary-law count on $X_0$, and
continues every nondegenerate law to nearby continuous nonseparable
interactions. It neither identifies the critical parameter for
$L_0(t,s)=t+s$ nor equates the number of homogeneous splitting states
with the number of all Gibbs measures.

\subsection{Compact families generated by datasets}
Let $\mathcal X$ and $\mathcal Y$ be nonempty compact metric spaces,
$\mathcal Y\subset\R$, and suppose
\[
 \mathsf f:\mathcal X\times[0,1]^2\to\R,\qquad
 \ell:\mathcal Y\times\R\to[0,\infty)
\]
are continuous. Only the restriction of $\ell$ to the compact range
of $\mathsf f$ is relevant. For $z=(x,y)$ define the symmetric loss
\begin{equation}\label{eq:symmetric-loss}
 \lambda_z(t,s)=\tfrac12\big[
 \ell(y,\mathsf f(x;t,s))+\ell(y,\mathsf f(x;s,t))\big].
\end{equation}
For a dataset $\mathcal D_N=(z_1,\ldots,z_N)$, put
\begin{equation}\label{eq:empirical}
 L_{\mathcal D_N}=\frac1N\sum_{i=1}^N\lambda_{z_i},\qquad
 M=\max_{z,t,s}\lambda_z(t,s)<\infty.
\end{equation}
Symmetrization specifies a genuine undirected interaction when the
original pair predictor is asymmetric. It is a modeling choice and
must be performed before interpreting the kernel as an unordered-edge
interaction.

\begin{proposition}\label[proposition]{prop:data-compact}
The closure in $C([0,1]^2)$ of
\[
 \{L_{\mathcal D_N}:N\ge1,\ \mathcal D_N\in(\mathcal X\times\mathcal Y)^N\}
\]
is compact, symmetric, nonnegative, and bounded above by $M$.
If $k\tanh(\beta M)<1$, one finite network with finitely many
addresses approximates the equilibrium models for all these datasets
to any prescribed sufficiently small interaction accuracy. The
boundary-law bound is~\eqref{eq:loss-bound}, and the
conditional-prediction bound is
\begin{equation}\label{eq:data-prediction}
 2\tanh\left\{\frac{\beta\varepsilon}{2}
       \left[m_\Lambda+
       \frac{kB_\Lambda}{1-k\tanh(\beta M)}\right]\right\}.
\end{equation}
\end{proposition}
\begin{proof}
Let $Q=[0,1]^2$ with its Euclidean metric and let
$\mathcal Z=\mathcal X\times\mathcal Y$. The map
$(z,p)\mapsto\lambda_z(p)$ is continuous on the compact product
$\mathcal Z\times Q$. It is therefore uniformly continuous. More
explicitly, define
\[
 \omega(r)=\sup\{|\lambda_z(p)-\lambda_z(q)|:
           z\in\mathcal Z,\ p,q\in Q,\ |p-q|\le r\}.
\]
Then $\omega(r)\to0$ as $r\downarrow0$. Every empirical average
satisfies
\[
 0\le L_{\mathcal D_N}(p)\le M,\qquad
 |L_{\mathcal D_N}(p)-L_{\mathcal D_N}(q)|\le\omega(|p-q|),
\]
because the corresponding inequalities hold for every summand and
averaging preserves them. Thus the family is uniformly bounded and
equicontinuous, independently of $N$ and of the data values.
Arzel\`a--Ascoli makes its closure, denoted by $\mathcal L$, compact
in $C(Q)$. If empirical averages converge uniformly, their limit
retains the inequalities $0\le L\le M$ and the identity
$L(t,s)=L(s,t)$, proving all the asserted closed properties.

It remains to explain how compactness gives one representation for
all sample sizes. Choose a finite sup-norm net in $\mathcal L$.
Use the representation construction in the proof of
\cref{thm:finite-network}, now on the loss domain $Q\subset\R^2$:
choose one translation address for each net center, and approximate
the seed by one neural network on the finite union of addressed
domains. That construction uses compactness and neural density;
it does not require the loss functions themselves to satisfy a
projective contraction condition. It gives symmetric loss readouts
$\widehat L$ with $\norm{\widehat L-L}_\infty<\varepsilon$ for
every $L\in\mathcal L$, using a finite set of addresses shared by all
datasets. Nonnegative clipping, if used, preserves this error bound
by the pointwise argument above.

Contraction is checked after applying the spin augmentation
$L\mapsto G_L$. Put $q_*=k\tanh(\beta M)<1$. Every target has
$q_{G_L}\le q_*$, while every approximating readout satisfies
$\norm{\widehat L}_\infty\le M+\varepsilon$ and hence
$q_{G_{\widehat L}}\le k\tanh(\beta(M+\varepsilon))$. For $k\ge2$,
choose $\varepsilon>0$ so small that
$\beta(M+\varepsilon)<\atanh(1/k)$; the strict hypothesis makes
this possible. For $k=1$, each finite $\varepsilon$ still gives a
strict contraction. Therefore the readouts have unique laws, and
\cref{thm:stability} gives
\[
 \norm{u_{G_{\widehat L}}-u_{G_L}}_{\osc}
 \le \frac{2k\beta\varepsilon}{1-q_*}.
\]
This is~\eqref{eq:loss-bound}. Inserting this bound and
$\delta\le\beta\varepsilon$ into~\eqref{eq:conditional} yields
\[
 2\tanh\left\{\tfrac14\left[
 2m_\Lambda\beta\varepsilon+
 B_\Lambda\frac{2k\beta\varepsilon}{1-q_*}\right]\right\},
\]
which is exactly~\eqref{eq:data-prediction} after factoring out
$\beta\varepsilon/2$. All constants depend on the common class,
not on the size or contents of a particular dataset.
\end{proof}

\begin{proposition}\label[proposition]{prop:statistical}
In the preceding setting, let $(Z_i)$ be independent identically
distributed with law $P$ on $\mathcal X\times\mathcal Y$, and define
\[
 L_N=\frac1N\sum_{i=1}^N\lambda_{Z_i},\qquad
 L_P(t,s)=\int\lambda_z(t,s)P(\dd z).
\]
Then $L_N\to L_P$ uniformly almost surely. If $q_{G_{L_P}}<1$ and
an orbit or finite-network approximation
$\widehat L_N\in C_{\mathrm{sym}}([0,1]^2)$ satisfies
$\norm{\widehat L_N-L_N}_\infty\le\varepsilon_N\to0$, its boundary
laws, chosen arbitrarily if necessary, converge almost surely to the
population boundary law, with
\begin{equation}\label{eq:statistical-bound}
 \norm{u_{G_{\widehat L_N}}-u_{G_{L_P}}}_{\osc}
 \le\frac{2k\beta}{1-q_{G_{L_P}}}
       \big(\varepsilon_N+\norm{L_N-L_P}_\infty\big).
\end{equation}
The corresponding fixed-subtree and conditional predictions converge.
The approximation and empirical models are strictly contractive
eventually, almost surely.
These conclusions hold on one probability-one event for every
sequence of approximations satisfying the displayed deterministic
error bounds. For a finite-network implementation, the network may
depend on $N$ as $\varepsilon_N$ decreases; the fixed-network assertion
of \cref{thm:finite-network} concerns a fixed prescribed accuracy.
\end{proposition}
\begin{proof}
Retain $Q=[0,1]^2$ and the common modulus $\omega$ from the preceding
proof. The population interaction is well defined, since
$0\le\lambda_z(p)\le M$. Integrating the common modulus bound gives
\[
 |L_P(p)-L_P(q)|\le\omega(|p-q|).
\]
In particular, $L_P$ is continuous; integration also preserves
symmetry and the range $[0,M]$.

For each integer $j\ge1$, choose $\eta_j>0$ with
$\omega(\eta_j)\le1/j$ and a finite $\eta_j$-net $Q_j\subset Q$.
At any fixed $q\in\bigcup_{j\ge1}Q_j$, the random variables
$\lambda_{Z_i}(q)$ are independent, identically distributed, and
bounded. The scalar strong law gives
$L_N(q)\to L_P(q)$ almost surely. The union of the finite sets
$Q_j$ is countable, so the intersection of these strong-law events
still has probability one; denote it by $\Omega_0$. Fix a sample
point in $\Omega_0$. For $p\in Q$, select $q\in Q_j$ with
$|p-q|\le\eta_j$. The triangle inequality gives
\[
 |L_N(p)-L_P(p)|
 \le |L_N(q)-L_P(q)|+2\omega(\eta_j).
\]
Taking the supremum over $p$ yields
\[
 \norm{L_N-L_P}_\infty
 \le\max_{q\in Q_j}|L_N(q)-L_P(q)|+2/j.
\]
For each fixed $j$, the maximum tends to zero because $Q_j$ is
finite. Hence $\limsup_N\norm{L_N-L_P}_\infty\le2/j$ for every
$j$, proving uniform convergence on $\Omega_0$.

Still on this same event, every admissible approximation obeys
\[
 \norm{\widehat L_N-L_P}_\infty
 \le\varepsilon_N+\norm{L_N-L_P}_\infty\longrightarrow0.
\]
The spin-augmentation identity proved above therefore gives
$G_{\widehat L_N}\to G_{L_P}$ uniformly. The same conclusion holds
for $G_{L_N}$. Continuity of $\Delta$ in
\eqref{eq:diameter-cont}, followed by continuity of $\tanh$, implies
that their contraction constants converge to $q_{G_{L_P}}<1$.
Thus both are strictly contractive for all sufficiently large $N$.
For any $N$, including earlier values for which uniqueness may
fail, \cref{thm:existence} supplies an approximating law and
\cref{thm:stability} applies with the population kernel as the
contractive reference. Its zero-residual bound is
\[
 \norm{u_{G_{\widehat L_N}}-u_{G_{L_P}}}_{\osc}
 \le\frac{2k}{1-q_{G_{L_P}}}
        \norm{G_{\widehat L_N}-G_{L_P}}_\infty,
\]
which becomes~\eqref{eq:statistical-bound} after the preceding
triangle inequality and the factor $\beta$ are inserted.

For a fixed finite connected subtree, the edge count and boundary
exponents are fixed finite constants. Both the log-kernel error
and the law error tend to zero, so
\cref{thm:local,prop:exact-conditioning,rem:latent-conditioning}
give the claimed local and conditional convergence. The probability-one
event $\Omega_0$ was constructed using only the data, before any
approximation or boundary law was chosen. Every later comparison is
deterministic on that event. This proves the stated simultaneous,
pathwise interpretation even when the approximations are selected
from the observed data.
\end{proof}

For an explicit finite-sample version, suppose additionally that all
$\lambda_z$ are $A$-Lipschitz on the parameter square with its Euclidean
metric and
$0\le\lambda_z\le M$, with $M>0$. If $s_\eta$ is the cardinality
of a finite $\eta$-net of that square, where $\eta>0$ and every point
is at distance at most $\eta$ from a net point, then for
$0<\alpha<1$, Hoeffding's
inequality~\cite{Hoeffding1963} and a
union bound give, with probability at least $1-\alpha$,
\begin{equation}\label{eq:hoeffding}
 \norm{L_N-L_P}_\infty
 \le2A\eta+M\sqrt{\frac{\log(2s_\eta/\alpha)}{2N}}.
\end{equation}
Here is the full net argument. For any fixed net point $q$ and
$t>0$, Hoeffding's inequality for independent variables in $[0,M]$
gives
\[
 \mathbb P\{|L_N(q)-L_P(q)|>t\}
 \le2\exp(-2Nt^2/M^2).
\]
A union bound over the $s_\eta$ net points bounds the probability
that any one of their errors exceeds $t$ by
$2s_\eta\exp(-2Nt^2/M^2)$. At
$t=M\sqrt{\log(2s_\eta/\alpha)/(2N)}$ this upper bound is
$\alpha$. On the complementary event, choose for any parameter
$p$ a net point $q$ at distance at most $\eta$. Both $L_N$ and
$L_P$ are $A$-Lipschitz, by averaging and integration, so
\[
 |L_N(p)-L_P(p)|
 \le |L_N(q)-L_P(q)|+|L_N(p)-L_N(q)|+|L_P(p)-L_P(q)|
 \le t+2A\eta.
\]
Taking the supremum proves~\eqref{eq:hoeffding}. Substitution in
\eqref{eq:statistical-bound}, or in \cref{cor:budget}, gives a
finite-sample equilibrium or prediction bound whenever the population
contraction hypothesis holds. This is consistency of the induced
equilibrium model; predictive accuracy relative to an external
classification or regression target is a separate statistical question.

\begin{corollary}\label[corollary]{cor:sample-budget}
Under the Lipschitz and boundedness assumptions of~\eqref{eq:hoeffding},
suppose $q_P:=q_{G_{L_P}}<1$. Fix $N\ge1$, $0<\alpha<1$,
$\eta>0$, and $\varepsilon_N\ge0$. Put
\begin{equation}\label{eq:sample-error}
 t_{N,\alpha}=\varepsilon_N+2A\eta+
 M\sqrt{\frac{\log(2s_\eta/\alpha)}{2N}}.
\end{equation}
There is an event of probability at least $1-\alpha$ on which the
following assertion holds for every symmetric continuous
$\widehat L_N$ satisfying
$\norm{\widehat L_N-L_N}_\infty\le\varepsilon_N$ and every candidate
$\widehat u\in X_0$. If
$\rho\ge\norm{\widehat u-\Psi_{G_{\widehat L_N}}\widehat u}_{\osc}$,
define
\begin{equation}\label{eq:sample-law-error}
 D_{N,\alpha}=\frac{\rho+2k\beta t_{N,\alpha}}{1-q_P}.
\end{equation}
Then $\norm{\widehat u-u_{G_{L_P}}}_{\osc}\le D_{N,\alpha}$.
For the finite-subtree belief with weight
$(G_{\widehat L_N},\widehat u)$ and the population splitting measure,
the conditional-expectation error for any $[-1,1]$-valued observable
on a fixed finite nonempty connected $\Lambda$ is at most
\begin{equation}\label{eq:sample-prediction}
 2\tanh\left(\frac{2m_\Lambda\beta t_{N,\alpha}
                         +B_\Lambda D_{N,\alpha}}4\right).
\end{equation}
This holds for common positive-probability observation events and
for the canonical exact observations of
\cref{prop:exact-conditioning,rem:latent-conditioning}. The
unconditional total-variation error is at most half of
\eqref{eq:sample-prediction}.
For numerical certification, a certified upper bound
$q_P\le\overline q_P<1$ may be used in place of $q_P$ in
\eqref{eq:sample-law-error}, together with certified upper bounds on
the other error inputs.
\end{corollary}
\begin{proof}
Let $\Omega_{N,\alpha}$ be the event constructed in the proof
of~\eqref{eq:hoeffding}. Its probability is at least $1-\alpha$,
and on it
\[
 \norm{L_N-L_P}_\infty
 \le2A\eta+M\sqrt{\frac{\log(2s_\eta/\alpha)}{2N}}.
\]
Fix a sample point in this event. For every admissible
$\widehat L_N$, the triangle inequality now gives
$\norm{\widehat L_N-L_P}_\infty\le t_{N,\alpha}$, so
\[
 \norm{G_{\widehat L_N}-G_{L_P}}_\infty
 =\beta\norm{\widehat L_N-L_P}_\infty
 \le\beta t_{N,\alpha}.
\]
Apply \cref{thm:stability} to the candidate $\widehat u$ and its
residual bound $\rho$, taking $G_{L_P}$ as the contractive reference.
This yields exactly
$\norm{\widehat u-u_{G_{L_P}}}_{\osc}\le D_{N,\alpha}$.

For the comparison of subtree densities, the difference of their
unnormalized log weights is a sum of $m_\Lambda$ edge errors and
vertex errors weighted by $b_v\ge0$. Its oscillation is at most
\[
 \Xi_{N,\alpha}^\Lambda
 :=2m_\Lambda\beta t_{N,\alpha}+B_\Lambda D_{N,\alpha}.
\]
Lemma~\ref{lem:TV}
therefore gives total-variation error at most
$\tanh(\Xi_{N,\alpha}^\Lambda/4)$, and an expectation of an
observable in $[-1,1]$ changes by at most twice this quantity. This is
\eqref{eq:sample-prediction}. Restriction to a common positive-probability
event leaves the log-weight oscillation bound unchanged. Freezing
coordinates and normalizing the resulting positive densities gives the
same conclusion for the canonical exact observations, as proved in
\cref{prop:exact-conditioning,rem:latent-conditioning}.

The event $\Omega_{N,\alpha}$ controls only the empirical interaction
and is chosen independently of the later deterministic comparisons.
Consequently the bound holds simultaneously for every approximation,
candidate, and certified residual that satisfy the hypotheses; they
may in particular be selected using the data. No contraction of the
approximate kernel is used. A bound from
\cref{prop:quad-certificate,prop:partition-quad} is an admissible
$\rho$, including its certified evaluation error. Finally, replacing
$q_P$ by an upper bound $\overline q_P<1$ only decreases the
denominator in~\eqref{eq:sample-law-error} and hence enlarges the
valid error bound.
\end{proof}

\subsection{An exactly solvable coexistence model}
The constant-interaction reduction is the classical homogeneous
Ising recursion~\cite{Georgii2011}. We give its proof on the full
latent-variable function space to justify continuation of every branch.
The example also shows that the contraction criterion is a sufficient
uniqueness test, rather than a classification theorem.

\begin{theorem}\label{thm:ising}
Let $L(t,s)\equiv J>0$, $\gamma=\beta J$, and
$\theta=\tanh\gamma\in(0,1)$. Every normalized boundary law is
constant in the latent coordinate and has
\begin{equation}\label{eq:cavity-law}
 h(t,-1)=1,\qquad h(t,+1)=e^{2a},\qquad
 a=k\atanh(\theta\tanh a).
\end{equation}
For $k=1$, there is exactly one boundary law, $a=0$.
For $k\ge2$, there is exactly one when $k\theta\le1$ and exactly
three when $k\theta>1$: $a=0$ and $a=\pm a_*$ with $a_*>0$.
Every one of these laws is nondegenerate when $k\theta\ne1$.
The corresponding measures are distinct homogeneous splitting Gibbs
measures. No assertion about the total number of DLR Gibbs measures
is made.
\end{theorem}
\begin{proof}
For $L\equiv J$, write $G((t,\sigma),(s,\tau))=\gamma\sigma\tau$.
For any input $u\in X_0$, the integral $a_{G,u}(t,\sigma)$ is
independent of $t$ because the kernel is. Hence $\Psi_Gu$ is constant
in $t$ separately for each spin, and every fixed point must have this
property. Normalization at $(0,-1)$ then forces $h(t,-1)=1$ for
all $t$. The other positive constant has the unique form $e^{2a}$
for a real number $a$. Conversely, any real number $a$ that solves
the scalar equation below defines a strictly positive normalized
continuous boundary law through these two constants. Thus the scalar
reduction exhausts the full solution set.

Substituting these constants into~\eqref{eq:two-component-f} gives
\[
 2a=k\log\frac{e^\gamma e^{2a}+e^{-\gamma}}
                       {e^{-\gamma}e^{2a}+e^\gamma}.
\]
To simplify, factor $e^a$ out of the numerator and denominator.
Their ratio becomes $\cosh(a+\gamma)/\cosh(a-\gamma)$.
The addition formula for $\cosh$ gives
\[
 \frac{\cosh(a+\gamma)}{\cosh(a-\gamma)}
 =\frac{1+\theta\tanh a}{1-\theta\tanh a}.
\]
Both denominators are positive because $0<\theta<1$ and
$|\tanh a|<1$. The identity
$\log((1+x)/(1-x))=2\atanh x$ therefore yields
$a=\phi(a)$, where $\phi(a)=k\atanh(\theta\tanh a)$.

The function $\phi$ is odd, strictly increasing, and bounded in
absolute value by $k\atanh\theta=k\gamma$. Its derivative at zero
is $k\theta$. For $a>0$, putting $z=\tanh a$ and differentiating
gives
\[
 \phi'(a)=\frac{k\theta(1-z^2)}{1-\theta^2z^2},\qquad
 \phi''(a)=
 -\frac{2k\theta(1-\theta^2)z(1-z^2)}{(1-\theta^2z^2)^2}<0.
\]
Thus $\phi'$ is strictly decreasing on $(0,\infty)$. Since
$\phi(0)=0$,
$\phi(a)=\int_0^a\phi'(r)\dd r>a\phi'(a)$ for $a>0$.
Consequently
\[
 \frac{\dd}{\dd a}\left(\frac{\phi(a)}a\right)
 =\frac{a\phi'(a)-\phi(a)}{a^2}<0.
\]
The ratio $\phi(a)/a$ tends to $k\theta$ as $a\downarrow0$ and
to zero as $a\to\infty$, the latter because $\phi$ is bounded.
If $k\theta\le1$, this ratio is strictly less than one for every
$a>0$, including the equality case $k\theta=1$, so there is no
positive nonzero solution. Oddness excludes negative nonzero
solutions as well. If $k\theta>1$, continuity and strict decrease
give exactly one positive solution $a_*$; oddness gives exactly one
negative solution $-a_*$. Zero is always a solution. These facts
prove all the counts, since $k=1$ necessarily has $k\theta<1$.

We next verify nondegeneracy on the entire anchored function space.
Let $u_a$ be the logarithmic law just constructed and put
$T=D_u\Psi_G(u_a)$. For arbitrary $v\in X_0$, differentiation
preserves the property that the output is independent of $t$ for
each spin, and anchoring forces the minus-spin output to be zero.
Hence the range of $T$ is contained in the one-dimensional space
spanned by the continuous function
$e(t,\sigma)=\boldsymbol 1_{\{\sigma=+1\}}$. On the scalar family
$u_a=2ae$, the recursion is $\Psi_G(2ae)=2\phi(a)e$.
Differentiating in $a$ shows that
$Te=\lambda e$ with $\lambda=\phi'(a)$. Since every $Tv$ lies in
the span of $e$, it follows that $T^2=\lambda T$ on all of $X_0$.
If $\lambda\ne1$, direct multiplication gives the bounded inverse
\[
 (I-T)^{-1}=I+\frac{T}{1-\lambda}.
\]
If $\lambda=1$, then $(I-T)e=0$ with $e\ne0$, so invertibility
fails. This establishes the exact nondegeneracy criterion on $X_0$.

At $a=0$, $\lambda=k\theta$, excluding precisely the critical
value. At the positive nonzero solution, strict concavity gives
$\lambda=\phi'(a_*)<\phi(a_*)/a_*=1$; it is positive, and the
negative solution has the same derivative because $\phi'$ is even.
Thus every law is nondegenerate when $k\theta\ne1$. Distinct scalar
values give distinct normalized laws, and \cref{prop:gibbs} then
gives distinct homogeneous splitting Gibbs measures.
\end{proof}

For $k=2$, taking $\tanh$ of the scalar fixed-point equation and
using the double-angle identity gives
\[
 z=\frac{2\theta z}{1+\theta^2z^2},\qquad z=\tanh a.
\]
For $z\ne0$, division by $z$ yields $\theta^2z^2=2\theta-1$.
When $\theta>1/2$ the resulting value satisfies $0<z^2<1$, since
$\theta^2-(2\theta-1)=(1-\theta)^2>0$. Thus the positive solution is
\begin{equation}\label{eq:explicit-k2}
 z_*:=\tanh a_* =\frac{\sqrt{2\theta-1}}{\theta},
 \qquad \theta>\tfrac12.
\end{equation}
At $\gamma=\log2$, $\theta=3/5$, and the three possible values of
$h(t,+1)$ are
\begin{equation}\label{eq:exact-values}
 1,\qquad \frac{7+3\sqrt5}{2},\qquad \frac{7-3\sqrt5}{2}.
\end{equation}
Indeed, $\tanh(\log2)=(4-1)/(4+1)=3/5$, and
\eqref{eq:explicit-k2} gives $z_*=\sqrt5/3$. Using
$e^{2a}=(1+\tanh a)/(1-\tanh a)$ and rationalizing the denominator
gives the two nontrivial values in~\eqref{eq:exact-values}; they are
reciprocals of one another. Furthermore, substitution of
$z_*^2=(2\theta-1)/\theta^2$ in the derivative formula simplifies
it to $\phi'(\pm a_*)=(1-\theta)/\theta$. Hence here
$\phi'(0)=6/5$ and $\phi'(\pm a_*)=2/3$.
The symmetric law is nondegenerate but
repelling for the scalar iteration; both nonzero laws are attracting.
Consequently, convergence from multiple initializations alone does
not certify that all boundary laws have been found.

\begin{figure}[tb]
\centering
\begin{tikzpicture}
\begin{axis}[
 width=0.79\textwidth,height=6.4cm,
 xmin=0,xmax=0.98,ymin=-1.08,ymax=1.08,
 xlabel={$\theta=\tanh(\beta J)$},ylabel={Cavity magnetization $z=\tanh a$},
 tick label style={font=\small},label style={font=\small},
 grid=major,grid style={gray!18},axis lines=left,
 legend style={at={(0.03,0.97)},anchor=north west,font=\small,
 draw=none,fill=white},
 ]
 \addplot[blue!75!black,very thick,domain=0:0.5,samples=2]{0};
 \addlegendentry{Attracting branches}
 \addplot[blue!75!black,very thick,forget plot,domain=0.50001:0.98,samples=180]
 {sqrt(2*x-1)/x};
 \addplot[blue!75!black,very thick,forget plot,domain=0.50001:0.98,samples=180]
 {-sqrt(2*x-1)/x};
 \addplot[orange!85!black,very thick,dashed,domain=0.5:0.98,samples=2]{0};
 \addlegendentry{Repelling symmetric branch}
 \addplot[black!40,densely dotted,forget plot] coordinates {(0.5,-1.08) (0.5,1.08)};
 \addplot[only marks,mark=*,black,forget plot] coordinates {(0.5,0)};
\end{axis}
\end{tikzpicture}
\caption{Exact homogeneous boundary laws for $k=2$, plotted from
\eqref{eq:explicit-k2}. At $\theta=1/2$ there is one degenerate
law; above it there are three nondegenerate laws. The diagram concerns
the boundary-law recursion, and does not enumerate all Gibbs measures.}
\label{fig:branches}
\end{figure}
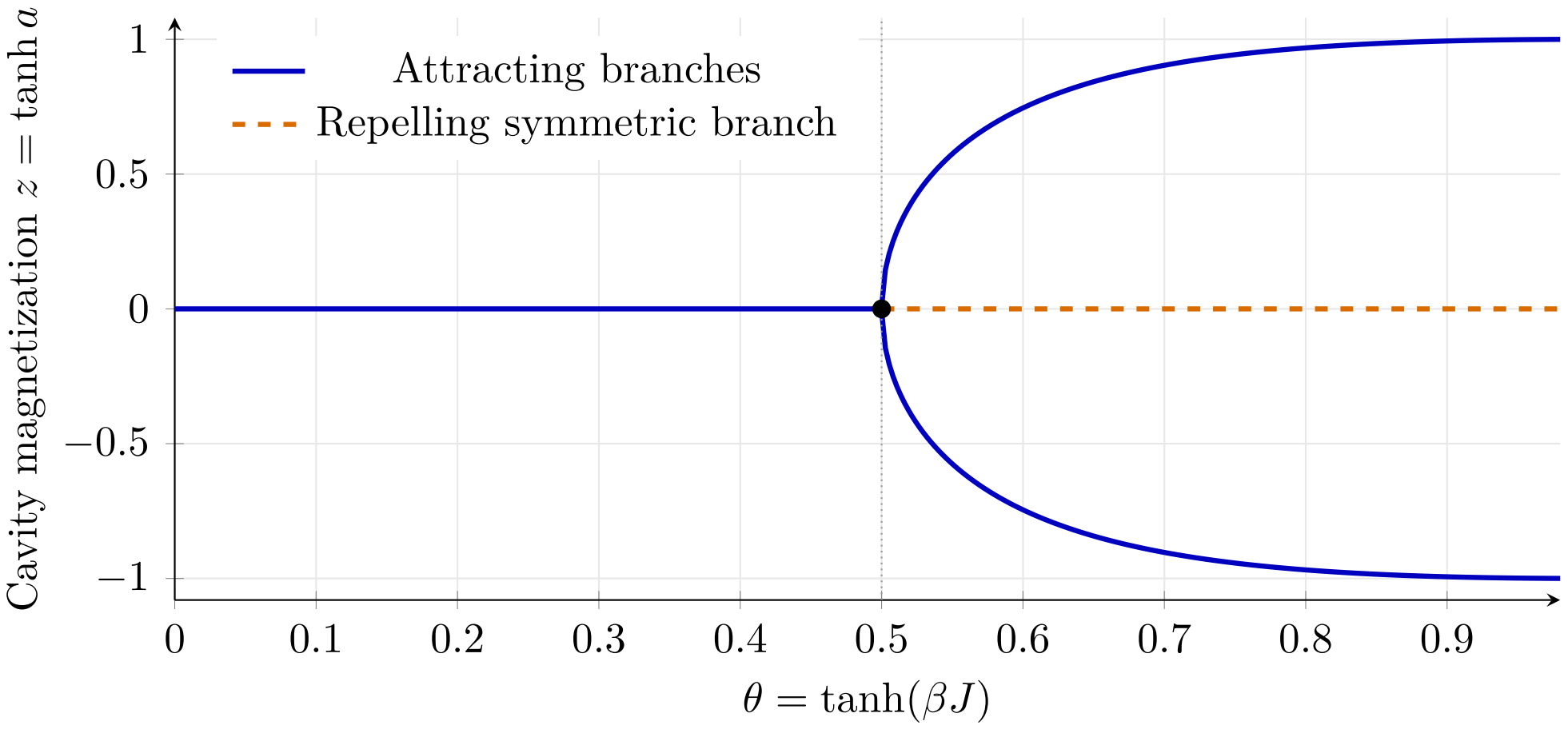

\begin{theorem}\label{thm:robust-ising}
Fix $k\ge2$, $\beta,J>0$, and assume
$k\tanh(\beta J)\ne1$. There exists $\eta>0$ such that every
$L\in C_{\mathrm{sym}}([0,1]^2)$ with
$\norm{L-J}_\infty<\eta$ has exactly one normalized homogeneous
boundary law if $k\tanh(\beta J)<1$, and exactly three if
$k\tanh(\beta J)>1$.
In the latter case one law is spin-symmetric and the other two are
interchanged by global spin reversal. These assertions hold for
all sufficiently accurate symmetric orbit approximations of $J$,
and also for sufficiently accurate approximations of every $L$ in
a suitably smaller neighborhood of $J$.
\end{theorem}
\begin{proof}
Let $G_J((t,\sigma),(s,\tau))=\beta J\sigma\tau$. By
\cref{thm:ising}, the set $\cB(G_J)$ consists of exactly one law in
the subcritical case and exactly three in the supercritical case.
Every one of these laws is nondegenerate under the strict hypothesis
of this theorem. Consequently \cref{thm:finite-count} gives an open
sup-norm neighborhood $\mathcal V$ of $G_J$ such that all kernels
in $\mathcal V$ have precisely the continued laws and no others.
Choose $r_G>0$ with the ball of radius $r_G$ about $G_J$ contained
in $\mathcal V$. Since
\[
 \norm{G_L-G_J}_\infty=\beta\norm{L-J}_\infty,
\]
any choice $0<\eta\le r_G/\beta$ gives the asserted count for
$\norm{L-J}_\infty<\eta$. All these kernels are symmetric, so the
laws have the Gibbs interpretation of \cref{prop:gibbs}.

For the symmetry assertion, let $S(t,\sigma)=(t,-\sigma)$ and
define $Ru=u\circ S-u(0,+1)$. This is a bounded linear map of
$X_0$ into itself: at $(0,-1)$ its value is zero, and
$\norm{Ru}_{\osc}=\norm u_{\osc}$ because composition with $S$
permutes the values and subtraction of a constant does not change
oscillation. A second application gives $R^2u=u$, using
$u(0,-1)=0$, so $R$ is an involution.

To check commutation explicitly, global spin invariance gives
$G_L(Sx,Sy)=G_L(x,y)$, and the reference measure is invariant under
$S$. Substitution $y\mapsto Sy$ in the defining integral yields
\[
 a_{G_L,Ru}(t,\sigma)
 =e^{-u(0,+1)}a_{G_L,u}(t,-\sigma).
\]
Therefore
\begin{align*}
 \Psi_{G_L}(Ru)(t,\sigma)
 &=k[\log a_{G_L,u}(t,-\sigma)-\log a_{G_L,u}(0,+1)]\\
 &=\Psi_{G_L}u(t,-\sigma)-\Psi_{G_L}u(0,+1)
 =(R\Psi_{G_L}u)(t,\sigma).
\end{align*}
Thus $R$ maps boundary laws to boundary laws for the same interaction.
At $L=J$, the laws have the form $u_a(t,\sigma)=a(1+\sigma)$,
and the formula for $R$ gives $Ru_a=u_{-a}$. Choose disjoint
small oscillation balls about these laws, with the ball about zero
invariant under $R$ and the two other balls interchanged by $R$.
The continuation theorem gives one and only one law in each ball
for sufficiently close $L$. Shrinking $\eta$ if necessary, uniqueness
in these balls implies that the central law is fixed by $R$ and
the other two are interchanged by $R$.

If $Ru=u$, evaluation at $(0,+1)$ gives
$u(0,+1)=-u(0,+1)$, hence $u(0,+1)=0$. The identity $Ru=u$
then reduces to $u(t,-\sigma)=u(t,\sigma)$ for every $t,\sigma$,
which is the claimed spin symmetry. The two other laws remain
distinct because they lie in disjoint continuation neighborhoods.

Finally, symmetric orbit readouts approximate $J$ arbitrarily well
by \cref{lem:universal}. Every readout whose loss error is less than
$\eta$ lies in the same count-preserving neighborhood. More uniformly,
if $\norm{L-J}_\infty<\eta/2$ and
$\norm{\widehat L-L}_\infty<\eta/2$, then
$\norm{\widehat L-J}_\infty<\eta$ by the triangle inequality.
This proves both approximation assertions, with a common tolerance
on the smaller neighborhood.
\end{proof}

\begin{proposition}\label[proposition]{prop:nonseparable-response}
Fix $k\ge1$, $\beta,J>0$, put $\theta=\tanh(\beta J)$, and suppose
$k\theta\ne1$. For
$L_\varepsilon(t,s)=J+\varepsilon(t-s)^2$, the branch continuing the
zero logarithmic law of the constant model is real analytic and
spin-symmetric. Denote it by $u_\varepsilon^0$. As $\varepsilon\to0$,
\begin{equation}\label{eq:nonseparable-response}
 u_\varepsilon^0(t,\sigma)=
 \varepsilon k\beta\theta(t^2-t)+O(\varepsilon^2)
 \quad\text{uniformly in }(t,\sigma)\in E.
\end{equation}
For all sufficiently small nonzero $\varepsilon$, this law is
nonconstant in the latent coordinate.
\end{proposition}
\begin{proof}
Put $G_0((t,\sigma),(s,\tau))=\beta J\sigma\tau$. The law $u_0=0$
is nondegenerate by \cref{thm:ising}, because $k\theta\ne1$.
The perturbation $\varepsilon\mapsto G_{L_\varepsilon}$ is an
affine, hence real-analytic, map into $C(E^2)$. Composing it with
the analytic continuation from \cref{thm:continuation} gives an
analytic branch $u_\varepsilon^0$ for $|\varepsilon|$ sufficiently
small. The spin-reversal involution from the proof of
\cref{thm:robust-ising} fixes $u_0$ and commutes with each perturbed
recursion. Choose a sufficiently small invariant oscillation ball
about zero in which continuation is unique. Both $u_\varepsilon^0$
and $Ru_\varepsilon^0$ are laws in that ball, so they coincide.
The final step of the preceding symmetry argument then shows that
the branch is spin-symmetric as an actual normalized function.

Write $\gamma=\beta J$. The log-kernel variation is
\[
 H((t,\sigma),(s,\tau))
 =\left.\frac{\dd}{\dd\varepsilon}G_{L_\varepsilon}
       ((t,\sigma),(s,\tau))\right|_{\varepsilon=0}
 =\beta\sigma\tau(t-s)^2.
\]
At $(G_0,0)$ the normalizing integral is $\cosh\gamma$, and the
kernel $P_{G_0,0}$ has density
$e^{\gamma\sigma\tau}/\cosh\gamma$ relative to
$\nu(\dd s,\dd\tau)$. The latent coordinate $s$ is uniform and
independent of the neighboring spin conditional on the starting spin.
Summing over $\tau$ gives
\[
 \int\sigma\tau\,P_{G_0,0}((t,\sigma),\dd s,\dd\tau)
 =\frac{e^\gamma-e^{-\gamma}}{e^\gamma+e^{-\gamma}}=\theta.
\]
Using~\eqref{eq:derivative-G}, including its anchoring at $(0,-1)$,
therefore gives
\begin{align*}
 b(t,\sigma):=D_G\Psi_{G_0}(0)[H](t,\sigma)
 &=k\beta\theta\left[\int_0^1(t-s)^2\dd s
                         -\int_0^1s^2\dd s\right]\\
 &=k\beta\theta[(t^2-t+1/3)-1/3]
 =k\beta\theta(t^2-t).
\end{align*}
In particular $b$ is spin-even and vanishes at $t=0$.

For any spin-even $v\in X_0$, write $v(s,\tau)=v_0(s)$.
Its expectation under $P_{G_0,0}((t,\sigma),\cdot)$ is simply
$\int_0^1v_0(s)\dd s$, independent of both $t$ and $\sigma$.
The two expectations in~\eqref{eq:derivative-u} consequently cancel,
so $D_u\Psi_{G_0}(0)v=0$. Applying this to $b$ gives
$(I-D_u\Psi_{G_0}(0))b=b$; invertibility implies
$(I-D_u\Psi_{G_0}(0))^{-1}b=b$. The response
formula~\eqref{eq:response} now identifies the derivative of the
branch at zero as $b$.

Analyticity gives the Taylor expansion
$u_\varepsilon^0=\varepsilon b+r_\varepsilon$ in $X_0$, with
$\norm{r_\varepsilon}_{\osc}\le C\varepsilon^2$ for some $C$ and
all sufficiently small $\varepsilon$. Norm equivalence
\eqref{eq:norm-equivalence} gives the same uniform remainder bound,
proving~\eqref{eq:nonseparable-response}. To see nonconstancy, subtract
the values at $t=0$ and $t=1/2$ for the same spin. The result is
\[
 u_\varepsilon^0(1/2,\sigma)-u_\varepsilon^0(0,\sigma)
 =-\frac{k\beta\theta}{4}\varepsilon+O(\varepsilon^2).
\]
Its linear coefficient is nonzero. Dividing by $\varepsilon$ and
letting $\varepsilon\to0$ shows that this difference cannot vanish
for any sufficiently small nonzero $\varepsilon$.
\end{proof}

\begin{example}\label[example]{ex:nonseparable}
Take $k=2$ and $\beta J=\log2$. For all sufficiently small nonzero
$\varepsilon$, the interaction
\[
 L_\varepsilon(t,s)=J+\varepsilon(t-s)^2
\]
has exactly three normalized homogeneous boundary laws by
\cref{thm:robust-ising}. Since $0\le(t-s)^2\le1$, the bound
$L_\varepsilon(t,s)\ge J-|\varepsilon|$ shows that choosing
$|\varepsilon|<J$ keeps it strictly positive. The factor
$e^{\beta\varepsilon(t-s)^2}$ is not a product of a function of $t$
and a function of $s$. Indeed, a separable positive kernel can be
written $a(t)b(s)$ with $a,b>0$, by changing their common sign if
necessary. Its logarithm $\log a(t)+\log b(s)$ has rectangular
difference at $(t,s),(t,0),(0,s),(0,0)$ equal to zero. The logarithm of
the displayed factor instead has rectangular difference
$-2\beta\varepsilon ts$, which is nonzero when $t=s=1$ and
$\varepsilon\ne0$. Thus coexistence persists for a genuine
continuous nonseparable kernel, without an algebraic elimination of
the integral equations. The spin-symmetric law is explicitly
\[
 u_\varepsilon^0(t,\sigma)=
 \frac65\beta\varepsilon(t^2-t)+O(\varepsilon^2)
\]
by \cref{prop:nonseparable-response}, and is nonconstant for small
nonzero $\varepsilon$. The theorem supplies a positive neighborhood
size, but does not assert a numerical value for it.
\end{example}

\section{Discussion}\label{sec:discussion}

The operator comparison and accurate subtree density provide a shared error budget for approximated equilibrium models. \eqref{eq:main-stability} uses two terms to differentiate between interaction and residual error, whereas \eqref{eq:budget} applies to both local probabilities and conditional predictions. The conditional estimate employs uniform log-likelihood control, making it applicable to uncommon occurrences without a probability denominator. Canonical positive densities allow for the comparison of accurate continuous data. When the residual is nonzero, finite-subtree beliefs may be controlled using the same estimates. However, consistency as the subtree evolves needs the boundary-law equation.

The numerical and statistical statements define the inputs required for this comparison. \Cref{prop:quad-certificate,prop:partition-quad} Binds a continuous-space residual using integration, continuity-modulus, and evaluation limits. \Cref{cor:sample-budget} introduces sampling errors.
Implementations must guarantee input limits, a contraction gap, or, for \cref{prop:local-validation}, an inverse-norm bound and invariant neighborhood. The final test validates an unstable branch.
This does not necessarily rule out other rules in the function space. Compactness provides qualitative global exclusion when all reference laws are nondegenerate.

This error analysis has applications in orbit and finite-network designs. The global seed represents all symmetric continuous log-kernels, whereas a finite network generates a limited number of readouts for a certain target family and tolerance. The direct finite-net demonstration demonstrates that the presence of a finite network does not constitute an extra universal approximation principle. Covering numbers limit the number of readouts, but neither structure determines the greatest address, breadth, or cost of discovering an address. Quantitative representation involves additional assumptions about the target class and a neural approximation approach.

The nonseparable Ising application uses the operator framework to preserve a complete boundary-law count over the whole continuous function space. The first version shows latent reliance on the spin-symmetric rule. These results focus on homogeneous splitting measures rather than degenerate crucial parameters. They do not identify a disturbed critical surface or include all Gibbs measurements. Explicit global perturbation radius would need a quantitative exclusion argument, in addition to local validation. Near degeneracy, the rising contraction denominator or inverse linearization represents the loss of conditioning. Bifurcation analysis is necessary to define branches at criticality. Extensions to noncompact spin spaces or spatially inhomogeneous models need integrability and tightness estimates, as well as edge boundary law families.

\section*{Statements and declarations}

\paragraph{Funding.} No funding was received for this work.

\paragraph{Competing interests.} The author declares that he has no competing interests.

\paragraph{Data availability.} No datasets were generated or analyzed during this study.

\paragraph{Author contribution.} The author is responsible for the conception, analysis, and writing of the manuscript.

% Author-specific declarations must be completed by the authors before submission.
% In particular, confirm competing interests, funding (if any), author
% contributions, and any other disclosures required by the submission interface.

\end{document}